\documentclass[11pt]{article}
\usepackage[a4paper,margin=1in]{geometry}
\usepackage[T1]{fontenc}
\usepackage{lmodern}
\usepackage{amsmath,amssymb,amsthm,mathrsfs}
\usepackage{graphicx,booktabs,tabularx,array}
\usepackage[shortlabels]{enumitem}
\usepackage{setspace}
\usepackage[numbers,square,sort&compress]{natbib}
\usepackage{hyperref}
\hypersetup{colorlinks=true,linkcolor=blue,citecolor=blue,urlcolor=blue,
  pdftitle={SDE Approximation of Zeroth-Order Stochastic Gradient Descent},pdfauthor={}}
\usepackage{xcolor}
\usepackage[normalem]{ulem}

\allowdisplaybreaks
\setlist{nosep,leftmargin=*}
\newtheorem{theorem}{Theorem}[section]
\newtheorem{proposition}[theorem]{Proposition}
\newtheorem{lemma}[theorem]{Lemma}
\newtheorem{corollary}[theorem]{Corollary}
\theoremstyle{definition}

\newtheorem{assumption}{Assumption}
\theoremstyle{remark}
\newtheorem{remark}[theorem]{Remark}

\newcommand{\E}{\mathbb{E}}

\newcommand{\Law}{\operatorname{Law}}
\newcommand{\dist}{\operatorname{dist}}
\newcommand{\dd}{\,\mathrm{d}}

\newcommand{\wto}{\overset{\mathscr{D}}{\rightarrow}}
\renewcommand{\epsilon}{\varepsilon}
\newcolumntype{Y}{>{\raggedright\arraybackslash}X}

\usepackage{microtype,mathtools,needspace}
\newtheorem{example}[theorem]{Example}

\DeclareMathOperator{\argmin}{argmin}
\numberwithin{equation}{section}

\title{SDE Approximation of Zeroth-Order Stochastic Gradient Descent: Finite-Time Error Bound and Long-Time Agreement}
\author{%
  Yanwei Jia\thanks{%
    Department of Systems Engineering and Engineering Management,
    The Chinese University of Hong Kong,
    Shatin, New Territories, Hong Kong SAR.
     \href{mailto:yanweijia@cuhk.edu.hk}
    {\texttt{yanweijia@cuhk.edu.hk}}.%
  }
  \and
  Du Ouyang\thanks{%
    Centre de Math\'{e}matiques Appliqu\'{e}es, \'{E}cole Polytechnique, Palaiseau 91128, France.
     \href{mailto:du.ouyang@polytechnique.edu}{\texttt{du.ouyang@polytechnique.edu}}.%
  }
}
\date{}

\begin{document}
\maketitle
\begin{abstract}
We analyze a two-point zeroth-order stochastic gradient descent (ZOSGD) method for minimizing a smooth objective function when only the noisy function values can be queried, where
the variance of the observation noise may depend on the query point.
We approximate the ZOSGD iterates by a stochastic differential equation
(SDE) whose coefficients are determined by the bias of the gradient
estimate and the variance of the observation noise. We bound the
distance between their marginal laws on finite horizons in terms of the
bounded Lipschitz metric. With suitable regularity conditions, we show that the laws of their paths are also close under this metric, and the long-term behavior of the ZOSGD is characterized by the limiting distribution of the same SDE, which is easier to analyze. Conversely, by tuning coefficients of the SDE to satisfy a desired property, we can determine how to tune the step sizes and perturbation radius for ZOSGD so that the latter enjoys the same property. In particular, the SDE can be
chosen as the gradient flow or as the overdamped Langevin dynamics, so
that the ZOSGD iterates converge to the minimizer or to a Gibbs distribution.
\end{abstract}

\section{Introduction}\label{sec:introduction}

Optimizing a complicated or black-box function when only the noisy
function value can be observed at the queried point is a common
challenge in various contexts, ranging from training a large
language model to finding trading strategies in stock markets. This
problem is known as a continuum-armed bandit problem since there is a continuum of choices and upon every choice, only a
noisy evaluation is observed
\citep{agrawal1995continuum,shamir2017optimal}; and it is also
typical in simulation-based optimization in which the function value can
only be simulated by a (black-box) system
\citep{spall2003introduction,larson2019derivative}. In such a scenario, a
common approach is to use the noisy function evaluations to construct an
estimate of the gradient and then adopt the stochastic gradient descent iteration.

Conventionally, these algorithms are studied under the stochastic
approximation framework, and in particular, their long-run behavior is
often described by an ordinary differential equation (ODE) when the step
size satisfies the typical conditions \citep[cf.][and many others]{kushner1978stochastic,borkar2000ode}, under which the noise averages out. However, the ODE system does not reflect the finite-time
behavior of the algorithm. As a consequence, two important limitations
arise. First, the step sizes tuned based on the ODE limit may cause
the trajectory of the iterates to oscillate within any finite time
horizon, since the ODE only guarantees asymptotic stability. Second, a practical implementation of such an
algorithm may not strictly follow the theoretical conditions required by
the ODE limit, and the algorithm is often stopped early due to the
computational budget, so the dynamics it actually follows remain
unknown.

In this paper, we use the solution to a stochastic differential equation (SDE) to approximate
the iterates of a well-celebrated zeroth-order stochastic gradient
descent (ZOSGD) method \citep{nesterov2017random}, which uses the two-point gradient
estimate, here with independent observation
noises at the two query points, and we aim to quantify how close
our approximation is within any finite time horizon in terms of the laws
of the ZOSGD iterates and of their whole (interpolated) trajectory paths.
ZOSGD approximates the gradient by two noisy observations of the
objective function. The drift of the corresponding SDE consists of the gradient and
the bias of this approximation, and the diffusion coefficient is determined
by the variance of the observation noise.
Thus, the behavior of ZOSGD can be well described and interpreted
through the properties of an SDE. Moreover, the long-run behavior of
ZOSGD is also naturally implied by the SDE counterpart under mild regularity conditions.

As a consequence, to understand the behavior of ZOSGD, it suffices to study the SDE, which is
easier to analyze and provides transparent structural insights. Indeed, for an SDE, It\^o's formula turns Lyapunov approach into
differential inequalities \citep[cf.][]{meyn1993stability,khasminskii2012stochastic}, and it becomes easier to establish the distance between SDE trajectories to other benchmark SDEs or ODEs. Conversely, one can first
choose coefficients for which the SDE converges to a desired limit, such
as a minimizer or a Gibbs distribution, and then determine from them the
step sizes and perturbation radius of ZOSGD.

\paragraph{Framework.}
An observation at a query point $y$ is $U(y)+\eta$, where the
observation noise $\eta$ has a conditional distribution $\mathcal K(y,\dd e)$ with conditional mean 0 and variance $v(y)$; that is, $\int e \mathcal K(y,\dd e) = 0$ and $\int e^2 \mathcal K(y,\dd e) = v(y)$. At iteration $n$, ZOSGD draws 
$Z_n\sim\mathcal N(0,I_d)$ independently of the past and queries the
two points $X_n\pm\sqrt{\gamma_n}Z_n$; here $\mathcal N(0,I_d)$
denotes the standard Gaussian distribution on $\mathbb R^d$. Given the past and $Z_n$, the two
observation noises $\eta_n^\pm$ are independent with distributions
$\mathcal K(X_n\pm\sqrt{\gamma_n}Z_n,\cdot)$ respectively. ZOSGD uses only the noisy
observations $U(X_n\pm\sqrt{\gamma_n}Z_n)+\eta_n^\pm$ and defines the recursion by 
\begin{equation}\label{dif:recursion}
 X_{n+1}=X_n-\frac{a_nZ_n}{2\sqrt{\gamma_n}}
 \bigl\{U(X_n+\sqrt{\gamma_n}Z_n)+\eta_n^+
 -U(X_n-\sqrt{\gamma_n}Z_n)-\eta_n^-\bigr\},
\end{equation}
where $a_n>0$ is the step size and $\sqrt{\gamma_n}>0$ is the radius of the stochastic perturbation, called the smoothing parameter
in~\citep{nesterov2017random}. In general, $\{a_n\},\{\gamma_n\}$ are two deterministic sequences that are tuned accordingly. We consider the following mild conditions: 
$\lim_{n\to\infty}a_n=\lim_{n\to\infty}\gamma_n=0$, and
$\sum_na_n=\infty$. Hence, the accumulated learning rate $t_n:=\sum_{j<n} a_j$ is analogous to the total run-time of the iterate $X$, and we aim to construct a continuous-time process $Y$ that resembles this iterate. In particular, it implies that the marginal distribution of $Y_{t_n}$ is close to that of $X_n$.

In contrast to the standard unbiased SGD in which the step size alone controls the magnitude of the observational noise, the behavior of ZOSGD is in addition affected by its level of perturbation $\gamma_n$ as well as the interaction between them. On the one hand, the zeroth-order gradient is in general a biased estimate of the actual gradient of the objective function $\nabla U$, and the conditional bias is typically controlled by the magnitude of $\gamma_n$ through 
\[\begin{aligned}
& \E\left[\frac{Z_n}{2\sqrt{\gamma_n}}\bigl\{U(X_n+\sqrt{\gamma_n} Z_n)-U(X_n-\sqrt{\gamma_n} Z_n)\bigr\} \bigg| X_n \right] - \nabla U(X_n) \\
= & \E\left[ \nabla U(X_n+\sqrt{\gamma_n} Z_n) - \nabla U(X_n) \mid X_n \right] = \frac{\gamma_n}{2}\nabla\Delta U(X_n)+O(\gamma_n^2) ,    
\end{aligned}  \]
under suitable regularity conditions of the function $U$. Hence, the conditional mean of the increment $X_{n+1}-X_n|X_n$ is approximately $-a_n\left[ \nabla U(X_n) + \frac{\gamma_n}{2}\nabla\Delta U(X_n) \right]$. On the other hand, $\gamma_n$ also determines the effective step size on how observational noise $\eta_n^{\pm}$ is incorporated; and the resulting conditional covariance of the increment $X_{n+1}-X_n|X_n$ is approximately $\frac{a_n^2}{2\gamma_n}v(X_n)I_d$.

Motivated by these observations, we propose the following time-inhomogeneous SDE
\[
 \dd Y_t=-\Bigl\{\nabla U(Y_t)+\frac{\bar\gamma(t)}2\nabla\Delta U(Y_t)\Bigr\}\dd t
      +\sqrt{\frac{\bar q(t)v(Y_t)}{2}}\dd W_t,
\]
to approximate the ZOSGD iterates \eqref{dif:recursion}. Note that  \eqref{dif:recursion} does not introduce artificial noises in the recursion, and the diffusion coefficient of the SDE above
arises entirely from combination of the observation noises and perturbation noises. Here, two deterministic functions of time $\bar\gamma(\cdot)$ and $\bar q(\cdot)$ are the measurement of the squared perturbation radius $\gamma_n$ and $a_n/\gamma_n$ under the ``continuously running clock'' defined by the accumulated step sizes, such that $\bar\gamma(t_n) \approx \gamma_n$ and $\bar q(t_n)\approx a_n/\gamma_n$. 

As a consequence, the approximate SDE provides a transparent characterization of the impact of the perturbation level. The bias of the gradient estimate enters the drift through
$\bar\gamma$, and the observation variance enters the diffusion
coefficient through $\bar q$, which is roughly the ratio between the step size and the squared perturbation radius. In particular, the parameters $a_n$ and $\gamma_n$ of ZOSGD and the coefficients
$\bar\gamma$ and $\bar q$ of the SDE determine each other in both
directions.
For example, on the one hand, given step sizes $a_n$ and perturbation radius
$\sqrt{\gamma_n}$, we can take $\bar\gamma$ and $\bar q$ to be equal to $\gamma_n$
and $a_n/\gamma_n$ respectively on the grid point $t_n$, and to be equal to them on
each interval $[t_n,t_{n+1})$; this determines the SDE that the ZOSGD
iterates follow. On the other hand, given coefficients $\bar\gamma$ and
$\bar q$ for which the SDE has a desired limit, we define, starting
from $t_1=0$,
\begin{equation}\label{intro:design}
 \gamma_n=\bar\gamma(t_n),\qquad a_n=\bar q(t_n)\bar\gamma(t_n),\qquad
 t_{n+1}=t_n+a_n;
\end{equation}
this determines the step sizes and perturbation radius of ZOSGD.

Note that the Brownian motion part in the SDE is not due to an artificially added noise in the recursion like in those simulated annealing or Langevin dynamics algorithms; rather it appears naturally as a limiting distribution that captures all the noise (including the function evaluation noise and perturbation noise) in the iterate when the step size and the perturbation radius are selected properly. For example, when $\bar q\equiv1/\kappa$ with
$\kappa>0$ and $\bar\gamma\equiv0$, this SDE becomes time-homogeneous: $\dd Y_t=-\nabla U(Y_t)\dd t+\sqrt{v(Y_t)/(2\kappa)}\dd W_t$. It reduces to the well-known overdamped Langevin dynamics when $v$ is constant. Moreover, the behavior of ZOSGD is richer than the typical (first-order) SGD. For example, if  $ \lim_{t\to \infty} \bar \gamma(t) = 0$ and $ \lim_{t\to \infty} \bar q(t) \in (0,\infty)$, then ZOSGD iterates are likely to converge to a stationary distribution (like overdamped Langevin dynamics); if $\bar q(t)$ converges to 0 at different rates, then ZOSGD iterates are likely to converge to an ODE limit or a simulated annealing limit.

\paragraph{Main results.} 
\begin{itemize}
\item We deduce an upper bound for the distance between the marginal laws of the ZOSGD iterates and of the SDE in the bounded Lipschitz metric (Theorem~\ref{ti:theorem}). We further bound the distance of path laws between ZOSGD and its corresponding SDE (Theorem~\ref{ti:path}).
 \item The ZOSGD iterates converge in law to
 the limiting distribution of the SDE (Theorem~\ref{long:general}). This
 holds when the bound of Theorem~\ref{ti:theorem} tends to zero as
 $n\to\infty$, the laws of the ZOSGD iterates are tight, and the SDE
 converges to its limiting distribution uniformly in the starting time.
 More generally, Theorem~\ref{long:general}
 compares ZOSGD and the SDE started at iteration $n$ over a time horizon
 that may grow with $n$; this covers annealing, where the SDE takes
 longer to approach its limit as the noise decreases.
 \item Given a target SDE, the relation \eqref{intro:design}
 determines the step sizes $a_n$ and perturbation radius $\sqrt{\gamma_n}$
 of ZOSGD (Proposition~\ref{long:design}). In particular, the SDE can be
 chosen as the gradient flow, the overdamped Langevin dynamics or an
 annealing diffusion (Corollary~\ref{sc:corollary}). With these
 choices, the ZOSGD iterates converge to the global minimizers of $U$ for
 the annealing diffusion under the conditions of \citet{chiang1987diffusions} (Corollary~\ref{sc:annealing-limit}); for the Langevin dynamics, they
 converge to the Gibbs distribution when the observation
 variance is constant (Corollary~\ref{long:two-error}
 and \eqref{opt:gibbs}), and to the minimizer, with rates, when the
 variance vanishes at the minimizer and $U$ satisfies the
 Polyak--\L{}ojasiewicz (PL) condition (Theorem~\ref{thm:discrete-pl}
 and Corollary~\ref{long:unique-optimizer}).
\end{itemize}

\paragraph{Core techniques for the proof.}
Our proofs proceed in three steps. First, for the finite-time marginal bounds
(Theorem~\ref{ti:theorem}), we compare the one-step moments of ZOSGD and the
SDE and accumulate the local errors via a telescoping argument over the SDE
transition operators \citep{talay1990expansion}. Second, for path-space
convergence (Theorem~\ref{ti:path}), we establish tightness of the interpolated
paths and identify their limits through the martingale problem of the limiting
SDE. Third, for the long-term limits (Theorem~\ref{long:general}), we follow
the argument of \citet{benaim2017ergodicity} to combine finite-time
approximation with SDE convergence and tightness, allowing the comparison
horizon to grow with the iteration index so that slowly cooling regimes such as
simulated annealing are also covered.

\paragraph{Related work.}

Continuous-time processes have been widely adopted as an important tool in analyzing stochastic recursive algorithms \citep{maulen2025sde}. The most well-known results are the ODE methods for stochastic approximation, e.g., \citet{borkar2000ode,kushner2003stochastic}. By contrast, SDEs usually arise in two special scenarios. The first scenario is the SDE analysis for typical SGD algorithms, see, e.g.,
\citet{li2019stochastic,orvieto2019continuous,fontaine2021convergence,ankirchner2024comparison}, where the gradient noise has $O(1)$ variance and an SDE emerges as a finite-step-size approximation whose diffusion coefficient scales with the step size and vanishes as the step size tends to zero, unless the gradient noise is deliberately amplified \citep{li2021validity}. The second scenario is Langevin dynamics and simulated annealing, e.g., \citet{chiang1987diffusions,gelfand1991simulated,raginsky2017nonconvex} and many others, in which artificial noise is explicitly injected at every step in the recursion to produce a Brownian motion term. Our paper identifies a third scenario in the context of ZOSGD: because dividing noisy function differences by the perturbation radius amplifies the observation noise, SDEs appear naturally as the limiting dynamics. In particular, our SDEs arise without relying on a nonvanishing step size or injecting artificial noise as in the former two scenarios.

Among the zeroth-order (stochastic) optimization methods, there are generally two ways to estimate the gradient.
Finite-difference methods
\citep{kiefer1952stochastic,blum1954multidimensional,fabian1967stochastic} use two deterministic queries along every direction to estimate the gradient; and simultaneous-perturbation \citep{spall1992multivariate,nesterov2017random} queries two randomly selected points to estimate gradients. Both approaches introduce another tuning radius sequence in the recursion that affects the bias of the estimate and the amplification of the observation noise. Hence, despite our analysis is performed for the second approach, a similar tradeoff applies to the first approach and our analysis can be similarly conducted.

Conventional analysis for the convergence of ZOSGD also relies on ODEs, because ZOSGD in general belongs to a biased stochastic approximation algorithm. For example, \citet{kushner1978stochastic,spall1992multivariate,kushner2003stochastic} show that zeroth-order stochastic approximation tracks an ODE limit under typical conditions on the step size and the perturbation radius. Moreover, ZOSGD can be combined with Langevin dynamics and simulated annealing by artificially adding noise to the recursion \citep{maryak2008global,roy2022stochastic}. A notable exception is \citet[Theorem~2]{maryak2008global}, which proves global convergence for the simultaneous perturbation stochastic approximation (SPSA) without added noise, using the gradient estimation error itself; however, it relies on an abstract large-deviation assumption under a summable-variance schedule ($\sum_k a_k^2/\gamma_k<\infty$ in our notation, i.e., $\int_0^\infty\bar q(t)\dd t<\infty$, unlike our annealing regime in Section~\ref{sc:annealing}) and does not identify an approximating SDE. In contrast, we explicitly characterize the approximating SDE of \eqref{dif:recursion}---with diffusion governed by the observation variance and $a_n/\gamma_n$---and obtain both finite-time error bounds and global annealing convergence directly from it.

\paragraph{Organization.}

Section~\ref{sec:model} states the formal assumptions on the observations.
Section~\ref{sec:diffusion} gives the finite-time approximation of the
marginal laws and of the paths, as well as the
long-term agreement. Section~\ref{sec:optimization} designs the scaling from the SDE and
treats the gradient flow, the
Langevin dynamics, and an annealing diffusion. Section~\ref{sec:conclusion}
concludes. Appendix~\ref{app:one-step} collects one-step estimates for
\eqref{dif:recursion}, and Appendices~\ref{app:section3} and~\ref{app:section5} contain the proofs of the
results of Sections~\ref{sec:diffusion}
and~\ref{sec:optimization}, respectively.

\paragraph{Notation.}
We write $|\cdot|$ for the Euclidean norm, $\|\cdot\|$ for the operator
norm of matrices and multilinear maps, $\Law(\xi)$ for the law of a
random variable $\xi$, and $\wto$ for weak convergence of probability
measures.

\section{Problem Setup}\label{sec:model}
We introduce the formal assumptions on the function evaluations and the ZOSGD iterates \eqref{dif:recursion} in this section. Recall that a function evaluation at the query point $y$ produces a random variable $U(y)+\eta$, where, given the queried point $y$, the observation error $\eta$ has conditional distribution $\mathcal K(y,\cdot)$ and $\mathcal K$ is a probability kernel from
$\mathbb R^d$ to $\mathbb R$. Suppose that the recursion \eqref{dif:recursion} starts
from a possibly random initial guess $X_1$. We denote by $\mathcal F_n$ the $\sigma$-field
generated by $X_1$ and $Z_j,\eta_j^+,\eta_j^-$ for $j<n$, and define an enlarged $\sigma$-field
$\mathcal H_n:=\mathcal F_n\vee\sigma(Z_n)$ by further including the randomness of the perturbation at the $n$-th iteration.

\begin{assumption}\label{dif:assumptions}
\begin{enumerate}[(1)]
 \item $U\in C^2(\mathbb R^d)$ and $\nabla U$ is globally $L$-Lipschitz.
 \item There exist $p>2$ and $C\ge0$ such that for all
 $y\in\mathbb R^d$,
 \begin{equation}\label{dif:kernel-moments}
  \int e\,\mathcal K(y,\dd e)=0,\qquad
  \int e^2\mathcal K(y,\dd e)=v(y),\qquad
  \int |e|^p\mathcal K(y,\dd e)\le C(1+|y|^p).
 \end{equation}
 \item $\sqrt v$ is globally Lipschitz.
 \item For every $n$, $Z_n$ is independent of $\mathcal F_n$ with law
 $\mathcal N(0,I_d)$, and
 \begin{equation}\label{dif:conditional-kernel}
  \Law((\eta_n^+,\eta_n^-)\mid\mathcal H_n)
  =\mathcal K(X_n+\sqrt{\gamma_n}Z_n,\cdot)
   \otimes \mathcal K(X_n-\sqrt{\gamma_n}Z_n,\cdot).
 \end{equation}
\end{enumerate}
\end{assumption}

Items (1)--(3) are standard smoothness and moment conditions; (4) says
that the two observations are independent given the query points. By
(3), $v(y)\le C(1+|y|^2)$. By Jensen's inequality, the moment bound in
\eqref{dif:kernel-moments} also holds with $p$ replaced by $\min\{p,3\}$.
Hence, without loss of generality, $p=2+\delta$ with $\delta\in(0,1]$.

For example, let $\varepsilon_n^+,\varepsilon_n^-$ be independent copies
of a random variable $\varepsilon$ with $\mathbb E[\varepsilon]=0$,
$\mathbb E[\varepsilon^2]=1$ and $\mathbb E[|\varepsilon|^p]<\infty$,
independent of $\mathcal H_n$, and define
$\eta_n^\pm:=\sigma(X_n\pm\sqrt{\gamma_n}Z_n)\varepsilon_n^\pm$ for a
nonnegative Lipschitz function $\sigma$. Then Assumption~\ref{dif:assumptions}(2)--(4) hold with
$v=\sigma^2$.

We consider deterministic step sizes and perturbation radius with mild diminishing conditions as follows.
\begin{assumption}\label{ass:schedule}
The step sizes $(a_j)$ and perturbation radius $(\sqrt{\gamma_j})$ are deterministic sequences satisfying
\begin{equation}\label{ti:schedule}
 a_j>0,\quad\gamma_j>0,\quad
 \lim_{j\to\infty}a_j=\lim_{j\to\infty}\gamma_j=0,\qquad
 \sum_{j=1}^\infty a_j=\infty.
\end{equation}
\end{assumption}
Under Assumption~\ref{ass:schedule}, we fix an integer $N_0\ge1$ such that $a_j,\gamma_j\le1$ for all $j\ge N_0$.
Note that the process $X$ is a Markov process, and we consider a time-shifted process $(X_j^{n,x})_{j\ge n}$, which stands for the iterates of
\eqref{dif:recursion} started at iteration $n$ from $X_n^{n,x}:=x$.

Recall that $t_j=\sum_{\ell<j}a_\ell$ stands for the effective total runtime of the ZOSGD iterates. For the time-shifted iterate starting from $n\in\mathbb N$, we define $s_j^{(n)}:=t_j-t_n$ as its effective runtime. Moreover, for $t\ge0$, we define $ k_n(t):=\max\{j\ge n:s_j^{(n)}\le t\}$ to be the closest grid point before time $t$, that is, $k_n(t)=j$ for $s_j^{(n)}\le t<s_{j+1}^{(n)}$. Lastly, to connect the discrete-time iterate with the continuous-time process, we introduce the (continuous) affine interpolation of the process $X^{n,x}$ by $\widehat X^{n,x}$, such as, for
$s_j^{(n)}\le t\le s_{j+1}^{(n)}$,
\[
 \widehat X^{n,x}(t):=X_j^{n,x}
 +\frac{t-s_j^{(n)}}{a_j}(X_{j+1}^{n,x}-X_j^{n,x}).
\]
Similarly, $\widehat X$ denotes the affine interpolation of the iterates
$(X_j)$ of \eqref{dif:recursion} with $\widehat X(t_j)=X_j$.

\section{Finite-time SDE approximation}\label{sec:diffusion}\label{dif:section}
We present the finite-time SDE approximation in this section. For each $n$ and fixed nonnegative functions
$\bar\gamma_n,\bar q_n\in L^1_{\rm loc}([0,\infty))$, we compare $\widehat X^{n,x}$ with the solution of
\begin{equation}\label{ti:sde}
 \begin{split}
 \dd Y_t^{n,x}
 &=-\left\{\nabla U(Y_t^{n,x})
       +\frac{\bar\gamma_n(t)}2\nabla\Delta U(Y_t^{n,x})\right\}\dd t+\sqrt{\frac{\bar q_n(t)v(Y_t^{n,x})}{2}}\dd W_t,
 \qquad Y_0^{n,x}=x .
 \end{split}
\end{equation}

Our analysis will keep the functions $\bar\gamma_n$ and $\bar q_n$ general, but to get an intuitive illustration, we may consider the ratio of the step size to the squared perturbation radius after the $n$-th iterate
\[
 q_n(t):=\frac{a_{k_n(t)}}{\gamma_{k_n(t)}}, \qquad t\ge0.
\]
And hence, a reasonable choice is to define a piecewise constant function $\bar\gamma_n(t)=\gamma_{k_n(t)}$ and
$\bar q_n=q_n$ 
on each interval $[s_j^{(n)},s_{j+1}^{(n)})$. Any other choices of $\bar \gamma_n,\bar q_n$ can also be adopted, and the approximation error will simply have additional terms that quantify the difference $\bar \gamma_n(t) - \gamma_{k_n(t)}$ and $\bar q_n(t) - q_n(t)$. When $\bar\gamma_n$ and
$\bar q_n$ do not depend on $n$, we write $\bar\gamma$, $\bar q$ and
$Y^x$ for simplicity.

\subsection{Finite-time error bounds}
\label{ti:subsection}
To describe the distance between two distributions, we introduce the following norms.
For $f\in C_b^3(\mathbb R^d)$, let
$\|f\|_{3,\infty}:=\max_{0\le r\le3}\sup_x\|D^rf(x)\|$, where $D^rf$ is
the $r$th derivative of $f$ and $D^0f=f$. For probability measures
$\nu,\widetilde\nu$ on $\mathbb R^d$, denote
\[
 d_3(\nu,\widetilde\nu)
 :=\sup_{\|f\|_{3,\infty}\le1}
   \left|\int f\dd\nu-\int f\dd\widetilde\nu\right|,
 \qquad
 d_{\rm BL}(\nu,\widetilde\nu)
 :=\sup_{\|f\|_\infty\le1,\ \operatorname{Lip}(f)\le1}
   \left|\int f\dd\nu-\int f\dd\widetilde\nu\right|,
\]
where $\operatorname{Lip}(f)$ is the Lipschitz constant of $f$.

\begin{assumption}
\label{qt:smooth-factor}
\begin{enumerate}[(1)]
\item $U\in C^4(\mathbb R^d)$ and its derivatives of orders $2,3, 4$ are bounded.
\item There exist $d'\in\mathbb N$ and
$S\in C^3(\mathbb R^d;\mathbb R^{d\times d'})$ such that
\[
 S(x)S(x)^\top=\frac{v(x)}{2}I_d,
 \qquad
 \sup_x\|D^rS(x)\|<\infty\quad(1\le r\le3).
\]
\end{enumerate}
\end{assumption}

Assumption~\ref{qt:smooth-factor} strengthens the smoothness conditions in Assumption~\ref{dif:assumptions}(1) and~(3). It is required only for Theorems~\ref{ti:theorem} and~\ref{ti:path} (and their consequences in Section \ref{sec:optimization}); the remaining results require only Assumption~\ref{dif:assumptions}. Note that Assumption~\ref{dif:assumptions} together with Assumption~\ref{qt:smooth-factor}(1) ensures that SDE \eqref{ti:sde} admits a unique strong solution in general, and Assumption~\ref{qt:smooth-factor}(1) is not needed when $\bar\gamma_n \equiv0$.

Under Assumption~\ref{qt:smooth-factor}, $\nabla U$ has bounded derivatives of orders $1,2,3$, and $\nabla U$ and $S$ grow at most linearly. We can choose $S$ to be smooth even when $\sqrt{v}$ is not. For example, if $v(x)=c|x-z|^2$ with
$c>0$, then $\sqrt{v/2}$ is not differentiable at $z$, while
the $d\times d^2$ matrix
$S_{i,(r,k)}(x):=\sqrt{c/2}\,\mathbf 1_{\{i=r\}}(x_k-z_k)$
is smooth.

\begin{theorem}\label{ti:theorem}
Suppose that Assumptions~\ref{dif:assumptions}, \ref{ass:schedule} and~\ref{qt:smooth-factor} hold, and let $\bar\gamma_n$ and $\bar q_n$ be
as in \eqref{ti:sde}. If $\bar\gamma_n\not\equiv0$ for some $n$, suppose
in addition that $U\in C^6$ has bounded derivatives of orders from $ 2$ to $ 6$. Then there exists $C\ge1$,
depending only on the dimensions, $p$, the constants in these
assumptions, the stated derivative bounds, $|\nabla U(0)|$ and
$\|S(0)\|$, such that, for $n\ge N_0$, $T\ge0$ and $x\in\mathbb R^d$,
\begin{align}
 \sup_{0\le t\le T}
 d_3\bigl(\Law(\widehat X^{n,x}(t)),\Law(Y_t^{n,x})\bigr)
 &\le C R_n(T)(1+|x|^2)^{p/2},\label{ti:d3}\\
 \sup_{0\le t\le T}
 d_{\rm BL}\bigl(\Law(\widehat X^{n,x}(t)),\Law(Y_t^{n,x})\bigr)
 &\le C R_n(T)^{1/3}(1+|x|^2)^{p/6},\label{ti:bl}
\end{align}
where
\begin{multline*}
 R_n(T):=
 \exp\left(C\sum_{j=n}^{k_n(T)}
            \left(a_j+\frac{a_j^2}{\gamma_j}\right)
             +C\int_0^T(\bar\gamma_n(t)+\bar q_n(t))\dd t\right)\\
 {}\times\left[
 \sum_{j=n}^{k_n(T)}
 \left\{\left(a_j+\frac{a_j^2}{\gamma_j}\right)^{1+\delta/2}
                         +a_j\gamma_j^2\right\}
 +\max_{n\le j\le k_n(T)}
                   \left(a_j+\frac{a_j^2}{\gamma_j}\right)\right.\\
 \left.{}+\int_0^T|\gamma_{k_n(t)}-\bar\gamma_n(t)|\dd t
       +\int_0^T|q_n(t)-\bar q_n(t)|\dd t\right].
\end{multline*}
\end{theorem}

The two
integrals come from replacing $\gamma_{k_n(t)}$ by $\bar\gamma_n$ in the drift
and $q_n$ by $\bar q_n$ in the diffusion coefficient. For
$\bar\gamma_n(t)=\gamma_{k_n(t)}$ and $\bar q_n=q_n$, both integrals
vanish.

The following example shows the size of $R_n(T)$ for polynomial step
sizes. Recall that $p=2+\delta$ with $\delta\in(0,1]$, and that
$\delta=1$ if the moment bound in \eqref{dif:kernel-moments} holds with
$p=3$.

\begin{example}\label{ti:polynomial}
Suppose that Assumptions~\ref{dif:assumptions} and~\ref{qt:smooth-factor}
hold, and let $a_j\le Aj^{-\alpha}$ for all $j$, with $A>0$ and
$0<\alpha\le1$, and $\sum_ja_j=\infty$. Then for every $T\ge0$ there
exists $C_T\ge0$ such that for all $n\ge N_0$ the following bounds hold.
\begin{enumerate}[(i)]
 \item Let $q$ be a positive Lipschitz function on $[0,\infty)$ with
 $q\le q_1$, let $\gamma_j:=a_j/q(t_j)$ with
 $\lim_{j\to\infty}\gamma_j=0$, and let $\bar\gamma_n\equiv0$ and
 $\bar q_n(t):=q(t_n+t)$, so that \eqref{ti:sde} is
 \[
  \dd Y_t=-\nabla U(Y_t)\dd t+\sqrt{\frac{q(t_n+t)v(Y_t)}2}\dd W_t .
 \]
 Then
 \[
  R_n(T)\le C_T\Bigl(n^{-\alpha\delta/2}+\sup_{j\ge n}\gamma_j\Bigr).
 \]
 If, in addition, $q\ge q_0$ for a constant $q_0>0$, then
 $R_n(T)\le C_Tn^{-\alpha\delta/2}$. For $q\equiv1/\kappa$, we have
 $\gamma_j=\kappa a_j$, and \eqref{ti:sde} is the time-homogeneous SDE
 $\dd Y_t=-\nabla U(Y_t)\dd t+\sqrt{v(Y_t)/(2\kappa)}\dd W_t$.
 \item Let $\gamma_j\le Bj^{-\beta}$ and $a_j/\gamma_j\le Bj^{\beta-\alpha}$
 for all $j$, with $B>0$ and $0<\beta<\alpha$, and let
 $\bar\gamma_n\equiv0$ and $\bar q_n\equiv0$, so that \eqref{ti:sde} is
 the gradient flow $\dot y=-\nabla U(y)$. Then
 \[
  R_n(T)\le C_Tn^{-\min\{\alpha\delta/2,\,\beta,\,\alpha-\beta\}}.
 \]
 \item Let $\gamma_j=Bj^{-\beta}$ with $B>0$ and $0<\beta\le\alpha$, let
 $\bar\gamma_n(t)=\gamma_{k_n(t)}$ and $\bar q_n=q_n$, so that the
 coefficients of \eqref{ti:sde} are taken from the scaling itself, and
 suppose in addition that $U\in C^6(\mathbb R^d)$ and that its
 derivatives of orders $5$ and $6$ are bounded. Then
 \[
  R_n(T)\le C_Tn^{-\min\{\alpha\delta/2,\,2\beta\}}.
 \]
\end{enumerate}
\end{example}

In case (iii), the drift of \eqref{ti:sde} contains the bias term
$\frac{\bar\gamma_n(t)}2\nabla\Delta U$, which is dropped in case (ii).
This improves the contribution of the bias to $R_n(T)$ from
$n^{-\beta}$ to $n^{-2\beta}$.

The following remark compares case (i) with the SDE of \citet{fontaine2021convergence}.

\begin{remark}
For stochastic gradient descent with step sizes $cj^{-\rho}$, $j\ge1$,
where $c>0$ and $\rho\in[0,1)$, the SDE of \citet[Equation~(2)]{fontaine2021convergence} reads
\[
 \dd\widetilde Y_s=-(c_\rho+s)^{-\rho}\bigl\{\nabla U(\widetilde Y_s)\dd s
   +c_\rho^{1/2}\Sigma(\widetilde Y_s)^{1/2}\dd B_s\bigr\},
\]
where $c_\rho:=c^{1/(1-\rho)}$ and $\Sigma$ is the covariance of the
stochastic gradient. With the time change
$t=\int_0^s(c_\rho+r)^{-\rho}\dd r$, the process
$Y_t:=\widetilde Y_s$ solves
\eqref{ti:sde} with $\frac v2I_d$ replaced by $\Sigma$,
$\bar\gamma\equiv0$ and $\bar q=q$, where
\[
 q(t):=c_\rho\{c+(1-\rho)t\}^{-\rho/(1-\rho)},\qquad t\ge0.
\]
Hence, if $\Sigma=\frac v2I_d$, the SDE of case (i) with this $q$ is
their time-changed SDE started at time $t_n$. The corresponding
perturbation radius are $\gamma_j=a_j/q(t_j)$, which tend to zero when
$\rho<\alpha$.
\end{remark}

\begin{corollary}\label{ti:forward}
Under the hypotheses of Theorem~\ref{ti:theorem}, let $\xi_n$ be a
random variable independent of $(Z_j,\eta_j^{\pm})_{j\ge n}$ and of the Brownian
motion, and start $\widehat X^{n,\cdot}$ and $Y^{n,\cdot}$ from
$\xi_n$. Then, almost surely, for $0\le t\le T$,
\begin{align*}
 d_3\bigl(\Law(\widehat X^{n,\xi_n}(t)\mid\xi_n),
                 \Law(Y_t^{n,\xi_n}\mid\xi_n)\bigr)
 &\le\min\{2,CR_n(T)(1+|\xi_n|^2)^{p/2}\},\\
 d_{\rm BL}\bigl(\Law(\widehat X^{n,\xi_n}(t)\mid\xi_n),
                 \Law(Y_t^{n,\xi_n}\mid\xi_n)\bigr)
 &\le\min\{2,CR_n(T)^{1/3}(1+|\xi_n|^2)^{p/6}\}.
\end{align*}
If the laws of $(\xi_n)$ are tight and $\lim_{n\to\infty}R_n(T)=0$, then
\[
 \lim_{n\to\infty}\sup_{0\le t\le T}
 d_{\rm BL}\bigl(\Law(\widehat X^{n,\xi_n}(t)),
                         \Law(Y_t^{n,\xi_n})\bigr)=0.
\]
Moreover, for $0\le t\le T$, if $\mathbb E|\xi_n|^p<\infty$, then
\[
 d_3\bigl(\Law(\widehat X^{n,\xi_n}(t)),\Law(Y_t^{n,\xi_n})\bigr)
 \le CR_n(T)\,\mathbb E(1+|\xi_n|^2)^{p/2};
\]
if $\mathbb E|\xi_n|^2<\infty$, then
\[
 d_{\rm BL}\bigl(\Law(\widehat X^{n,\xi_n}(t)),\Law(Y_t^{n,\xi_n})\bigr)
 \le CR_n(T)^{1/3}\,\mathbb E(1+|\xi_n|^2)^{p/6}.
\]
\end{corollary}

When $\xi_n=X_n$, sufficient conditions for the tightness of $(\Law(X_n))$ are given in Section~\ref{sec:optimization}, namely dissipativity (Proposition~\ref{fwd:stability}(i) and Corollary~\ref{sc:annealing-limit}) or the PL condition with vanishing variance at a unique minimizer (Corollary~\ref{long:unique-optimizer}).

\subsection{Path approximation}\label{ti:path-subsection}
For probability measures $\nu,\widetilde\nu$ on $C([0,T];\mathbb R^d)$, we define
\[
 d_{\mathrm{BL},T}(\nu,\widetilde\nu)
 :=\sup\left\{\left|\int f\dd\nu-\int f\dd\widetilde\nu\right|:
 \|f\|_\infty\le1,\
 |f(\omega)-f(\widetilde\omega)|\le 1\wedge\sup_{t\le T}|\omega(t)-\widetilde\omega(t)|\right\}.
\]

\begin{theorem}\label{ti:path}
Under the hypotheses of Theorem~\ref{ti:theorem}, suppose that
$\lim_{n\to\infty}R_n(T)=0$  and
\begin{equation}\label{ti:noise-ui}
 \lim_{M\to\infty}\sup_{n\ge N_0}
 \int_0^T q_n(t)\mathbf1_{\{q_n(t)>M\}}\dd t=0,
\end{equation}
for every $T<\infty$. Then, for every compact $K\subset\mathbb R^d$,
\begin{equation}\label{ti:path-comparison}
 \lim_{n\to\infty}\sup_{x\in K}
 d_{\mathrm{BL},T}\bigl(\Law(\widehat X^{n,x}|_{[0,T]}),
                       \Law(Y^{n,x}|_{[0,T]})\bigr)=0.
\end{equation}
Moreover, let $\xi_n$ be random variables whose laws are tight,
independent of $(Z_j,\eta_j^{\pm})_{j\ge n}$ and of the Brownian motion. Then
\[
 \lim_{n\to\infty}
 d_{\mathrm{BL},T}\bigl(\Law(\widehat X^{n,\xi_n}|_{[0,T]}),
                       \Law(Y^{n,\xi_n}|_{[0,T]})\bigr)=0.
\]
\end{theorem}

Condition \eqref{ti:noise-ui} says that the functions $q_n$,
$n\ge N_0$, are uniformly integrable on $[0,T]$. We use it to prove that
the laws of the paths are tight. It
holds, for instance, if $\sup_{j\ge N_0}a_j/\gamma_j<\infty$, and it
allows $q_n$ and $\bar q_n$ to have no limit as $n\to\infty$.

\subsection{Long-term agreement for the ZOSGD sequence}
\label{long:section}\label{sec:long-term}
We now study the iterates $(X_N)$ of \eqref{dif:recursion} as
$N\to\infty$. By Assumption~\ref{dif:assumptions}(4), the conditional
law of $(X_j)_{j\ge n}$ given $\mathcal F_n$ is the law of
$(X_j^{n,x})_{j\ge n}$ at $x=X_n$. We therefore compare $\widehat X^{n,x}$ with
$Y^{n,x}$ uniformly over $x$ in compact sets. For a compact
$K\subset\mathbb R^d$, $T\ge0$ and a probability measure $\pi$ on
$\mathbb R^d$, define
\begin{align*}
 e_n(T,K)&:=\sup_{x\in K}\sup_{0\le t\le T}
 d_{\rm BL}\bigl(\Law(\widehat X^{n,x}(t)),\Law(Y_t^{n,x})\bigr),\\
 A_n(T,K)&:=\sup_{x\in K}\sup_{T\le t\le T+1}
 d_{\rm BL}\bigl(\Law(Y_t^{n,x}),\pi\bigr).
\end{align*}

\begin{theorem}\label{long:general}
Suppose that Assumptions~\ref{dif:assumptions} and \ref{ass:schedule}
hold and that the laws of $(X_N)$ are tight. Let $\bar\gamma_n$
and $\bar q_n$ be coefficients in \eqref{ti:sde}, let $\pi$ be a
probability measure, and let $T_n\ge0$ satisfy
$\lim_{n\to\infty}|T_{n+1}-T_n|=0$. If $\bar\gamma_n\not\equiv0$ for some $n$, assume also that $U\in C^4$ has bounded derivatives of order $ 3$ and $ 4$. Then for every compact $K$ and
all sufficiently large $N$, with $m:=\max\{j:t_j+T_j\le t_N\}$, 
\begin{equation}\label{long:three-errors}
 d_{\rm BL}(\Law(X_N),\pi)
 \le e_m(T_m+1,K)+A_m(T_m,K)+2\,\mathbb P(X_m\notin K).
\end{equation}
Consequently, $\Law(X_N)\wto\pi$ if either of the following holds:
\begin{enumerate}[(i)]
 \item for every compact $K$ and every $T<\infty$,
 \begin{equation}\label{long:local-approx}
  \lim_{n\to\infty}e_n(T,K)=0,
 \end{equation}
 and
 \begin{equation}\label{long:general-attraction}
  \lim_{T\to\infty}\limsup_{n\to\infty}A_n(T,K)=0
  \quad\hbox{for every compact }K;
 \end{equation}
 \item for some such sequence $(T_n)$ and every compact $K$,
 \begin{equation}\label{long:growing}
  \lim_{n\to\infty}e_n(T_n+1,K)=0,\qquad
  \lim_{n\to\infty}A_n(T_n,K)=0.
 \end{equation}
\end{enumerate}
\end{theorem}

The proof is in Appendix \ref{sec:proof3.6}. We restart the SDE comparison at an earlier step $m$ with $t_N-t_m\in[T_m,T_m+1]$: over this window, the iterates stay close to $Y^{m,X_m}$ (error $e_m$) while $Y^{m,X_m}$ approaches $\pi$ (error $A_m$). (Such $m$ is well defined for large $N$ since $t_N\to\infty$ and $t_j+T_j>t_N$ for $j>N$.)

By Theorem~\ref{ti:theorem}, \eqref{long:local-approx} holds if
$\lim_{n\to\infty}R_n(T)=0$ for every $T$, and the first limit in
\eqref{long:growing} holds if $\lim_{n\to\infty}R_n(T_n+1)=0$, which can
be checked directly since $R_n(T)$ depends explicitly on $T$. Condition
\eqref{long:general-attraction} holds, for instance, if
\[
 \lim_{T\to\infty}\sup_{n\ge N_0}\sup_{t\ge T}\sup_{x\in K}
 d_{\rm BL}(\Law(Y_t^{n,x}),\pi)=0.
\]
If
$\lim_{n\to\infty}\gamma_n/a_n=\kappa\in(0,\infty)$ and
$\bar\gamma_n\equiv0$, $\bar q_n\equiv1/\kappa$, then $Y^{n,x}$ has the
law of the solution $Y^x$ of the time-homogeneous SDE \eqref{dif:sde}
below for every $n$, and \eqref{long:general-attraction} reduces to the
convergence of $\Law(Y_t^x)$ to $\pi$ uniformly over $x\in K$; see
Corollary~\ref{long:agreement}. Thus case~(i) involves only fixed
horizons and applies when the time needed for $Y^{n,x}$ to approach
$\pi$, uniformly over $x\in K$, is bounded in $n$, as for the gradient
flow and the Langevin diffusion (Section~\ref{sec:optimization}). For
annealing (Section~\ref{sc:annealing}), this time grows with $n$ as the
noise decreases, and case~(ii) applies with $T_n\to\infty$.

\section{Choice of the scaling and limits of the iterates}
\label{sec:optimization}\label{ti:scalings}

This section shows how to choose the step sizes $a_n$ and the
perturbation radius $\sqrt{\gamma_n}$ so that the ZOSGD iterates have a
desired limit. We start from an SDE \eqref{ti:sde} that converges to this desired limit, and we will show how to define $a_n$ and $\gamma_n$ from its coefficients $\bar\gamma$ and
$\bar q$, so that the ZOSGD iterates would also converge based on
Theorem~\ref{long:general}.

\subsection{Design of the scaling from the SDE}\label{sc:design-subsection}
To apply Theorem~\ref{long:general}, we need the bound $R_n(T)$ of
Theorem~\ref{ti:theorem} to tend to zero. The following proposition
shows that this holds when the step sizes and perturbation radius are
defined from the coefficients $\bar\gamma$ and $\bar q$ of the SDE by
\eqref{long:design-recursion}. We use these step sizes and perturbation
radius in all the examples below.

\begin{proposition}\label{long:design}
Suppose that Assumptions~\ref{dif:assumptions}
and~\ref{qt:smooth-factor} hold. Let $\bar q$ be a positive, bounded and
uniformly continuous function on $[0,\infty)$, and let $\bar\gamma$ be a
uniformly continuous function on $[0,\infty)$ with values in $(0,1]$ and
$\lim_{t\to\infty}\bar\gamma(t)=0$. Define $t_1:=0$ and, for $j\ge1$,
\begin{equation}\label{long:design-recursion}
 \gamma_j:=\bar\gamma(t_j),\qquad
 a_j:=\bar q(t_j)\bar\gamma(t_j),\qquad
 t_{j+1}:=t_j+a_j.
\end{equation}
Then $(a_j)$ and $(\gamma_j)$ satisfy Assumption~\ref{ass:schedule}, and
$t_j=\sum_{i<j}a_i$. Moreover, for the SDE \eqref{ti:sde} with
coefficients $\bar\gamma_n:=0$ and $\bar q_n(t):=\bar q(t_n+t)$, the
following hold.
\begin{enumerate}[(i)]
 \item $\lim_{n\to\infty}R_n(T)=0$ for every $T\ge0$, where
 $R_n(T)$ is as in Theorem~\ref{ti:theorem}.
 \item If the laws of $(X_n)$ are tight and
 \eqref{long:general-attraction} holds, then $\Law(X_n)\wto\pi$.
\end{enumerate}
If, in addition, $U\in C^6(\mathbb R^d)$ and its derivatives of
orders $5$ and $6$ are bounded, then (i) and (ii) also hold for the SDE
\eqref{ti:sde} with coefficients $\bar\gamma_n(t):=\bar\gamma(t_n+t)$
and $\bar q_n(t):=\bar q(t_n+t)$.
\end{proposition}

Dropping the bias term changes $R_n(T)$ by
at most $C_T\int_0^T\bar\gamma(t_n+t)\dd t\le C_TT\sup_{u\ge t_n}\bar\gamma(u)$,
which tends to zero as $n\to\infty$ (since $t_n\to\infty$ and $\lim_{t\to\infty}\bar\gamma(t)=0$), while avoiding the extra $C^6$ regularity requirement on $U$. Accordingly, in the examples below, we drop the bias term, that is,
$\bar\gamma_n=0$ and $\bar q_n(t)=\bar q(t_n+t)$; for the gradient
flow, we also replace $\bar q_n$ by $0$. We fix $\lambda\in(0,1]$ with
$\lambda e^{-t}\le\bar q(t)$ for all $t\ge0$ and define
\begin{equation}\label{sc:design}
 \bar\gamma(t):=\frac{\lambda e^{-t}}{\bar q(t)},
\end{equation}
which takes values in $(0,1]$. Then \eqref{long:design-recursion} gives
$a_n=\lambda e^{-t_n}$ and $e^{t_{n+1}}=e^{t_n}\exp(\lambda e^{-t_n})$.
Since $x\le e^x-1\le2x$ for $0\le x\le1$, we have
$e^{t_n}+\lambda\le e^{t_{n+1}}\le e^{t_n}+2\lambda$, and hence, since
$t_1=0$,
\begin{equation}\label{sc:clock}
 \lambda n\le e^{t_n}\le2n,\qquad
 \frac{\lambda}{2n}\le a_n\le\frac1n,\qquad n\ge1.
\end{equation}
We consider three target SDEs:
\begin{enumerate}[(a)]
 \item\label{sc:case-gradient} the gradient flow. We take $\bar q(t):=e^{-(1-r)t}$ with
 $0<r<1$, and $\lambda:=1$. Then $\gamma_n=e^{-rt_n}$ and
 $a_n/\gamma_n=e^{-(1-r)t_n}$, which are of orders $n^{-r}$ and
 $n^{r-1}$. Since $\bar q$ also tends to zero, we drop the noise term as
 well, that is, we replace $\bar q$ by $0$;
 \item\label{sc:case-langevin} a Langevin diffusion. We take $\bar q\equiv1/\kappa$ with
 $\kappa>0$, and $\lambda:=\min\{1,1/\kappa\}$. Then
 $\gamma_n=\lambda\kappa e^{-t_n}$ and $\gamma_n/a_n=\kappa$;
 \item\label{sc:case-annealing} an annealing diffusion. We take $\bar q(t):=1/(b\log(e+t))$ with
 $0<b\le1$, and $\lambda:=1$; the inequality
 $\lambda e^{-t}\le\bar q(t)$ holds since $b\log(e+t)\le e^t$. Then
 $\gamma_n=be^{-t_n}\log(e+t_n)$, which is of order $n^{-1}\log\log n$
 by \eqref{sc:clock}.
\end{enumerate}

\begin{corollary}\label{sc:corollary}
Suppose that Assumptions~\ref{dif:assumptions}
and~\ref{qt:smooth-factor} hold, that $\bar q$ is as in \ref{sc:case-gradient}, \ref{sc:case-langevin} or
\ref{sc:case-annealing}, and that $(a_n)$ and $(\gamma_n)$ are given by
\eqref{long:design-recursion} and \eqref{sc:design}. Let $R_n(T)$ be as
in Theorem~\ref{ti:theorem} with $\bar\gamma_n=0$ and $\bar q_n(t)=\bar q(t_n+t)$ in
cases \ref{sc:case-langevin} and~\ref{sc:case-annealing}, and with $\bar q_n=0$ in case~\ref{sc:case-gradient}. Then for every $T\ge0$, there
exists $C_T\ge0$ such that for all sufficiently large $n$,
\[
 R_n(T)\le C_T\times
 \begin{cases}
  n^{-\min\{r,\,1-r,\,\delta/2\}} & \text{in case \ref{sc:case-gradient}},\\
  n^{-\delta/2} & \text{in cases \ref{sc:case-langevin} and \ref{sc:case-annealing}}.
 \end{cases}
\]
In particular, the right-hand sides of \eqref{ti:d3} and \eqref{ti:bl}
tend to zero uniformly over $x$ in compact sets.
\end{corollary}

The subsections below identify the limits of these SDEs and, by
Theorem~\ref{long:general}, of the iterates. For the Langevin diffusion,
the limit is its invariant distribution when the observation variance is
positive (Section~\ref{fwd:subsection}), and the minimizer when
the variance vanishes at the minimizer
(Section~\ref{sec:vanishing-variance}).

\subsection{The gradient flow}
\label{sc:gradient}

In case~\ref{sc:case-gradient}, with the bias and noise terms dropped, \eqref{ti:sde} is
the ordinary differential equation $\dot y=-\nabla U(y)$. Denote by $\phi_t(x)$ its solution with
$\phi_0(x)=x$. Then $\Law(Y_t^{n,x})$ is the point mass at
$\phi_t(x)$, and Theorem~\ref{ti:theorem} and
Corollary~\ref{sc:corollary} give
\[
 \sup_{0\le t\le T}
 d_{\rm BL}\bigl(\Law(\widehat X^{n,x}(t)),\delta_{\phi_t(x)}\bigr)
 \le C_Tn^{-\min\{r,1-r,\delta/2\}/3}(1+|x|^2)^{p/6}.
\]
Thus the iterates follow the gradient flow, as in the ODE method
\citep{kushner1978stochastic}. Since
$d_{\rm BL}(\delta_y,\delta_{x_*})\le|y-x_*|$,
\eqref{long:general-attraction} holds with $\pi=\delta_{x_*}$ if
$\lim_{t\to\infty}\sup_{x\in K}|\phi_t(x)-x_*|=0$ for every compact
$K$.
This is the case if $V:=U-\min U$ satisfies $|\nabla U|^2\ge2\mu V$ for
some $\mu>0$ and $U$ has a unique minimizer $x_*$. Indeed,
\[
 \frac{\dd}{\dd t}V(\phi_t(x))=-|\nabla U(\phi_t(x))|^2\le-2\mu V(\phi_t(x)),
\]
so $V(\phi_t(x))\le e^{-2\mu t}V(x)$, and the quadratic growth
$V(y)\ge\frac\mu2|y-x_*|^2$ \citep[Theorem~2]{karimi2020linear} yields
$|\phi_t(x)-x_*|^2\le\frac2\mu e^{-2\mu t}V(x)$. Hence, if the laws of
$(X_n)$ are tight, Theorem~\ref{long:general}(i) gives $X_n\to x_*$ in
probability.

\subsection{The time-homogeneous SDE}\label{fwd:subsection}

In case~\ref{sc:case-langevin}, the ratio
$\gamma_n/a_n$ is constant. More generally, when the ratio converges,
the restarted paths converge to a time-homogeneous SDE under
Assumption~\ref{dif:assumptions} alone. We consider schedules
satisfying
\begin{equation}\label{dif:schedule}
 a_j>0,\quad \gamma_j>0,\quad \lim_{j\to\infty}a_j=0,\quad
 \sum_{j=1}^{\infty}a_j=\infty,\quad
 \lim_{j\to\infty}\frac{\gamma_j}{a_j}=\kappa\in(0,\infty),
\end{equation}
which implies Assumption~\ref{ass:schedule}. Increasing $N_0$ if necessary,
we may assume
$1/(2\kappa)\le a_j/\gamma_j\le2/\kappa$ for all $j\ge N_0$. For
$\bar\gamma_n\equiv0$ and $\bar q_n\equiv1/\kappa$, \eqref{ti:sde} is the
time-homogeneous SDE
\begin{equation}\label{dif:sde}
 \dd Y_t=-\nabla U(Y_t)\dd t+
       \sqrt{\frac{v(Y_t)}{2\kappa}}\dd W_t.
\end{equation}
By Assumption~\ref{dif:assumptions}, the coefficients of \eqref{dif:sde} are globally Lipschitz.
Hence, for every $x$, \eqref{dif:sde} has a unique strong solution $Y^x$
with $Y_0^x=x$. We denote by $P_t(x,\cdot):=\Law(Y_t^x)$ the transition
kernel of \eqref{dif:sde}. It acts on a bounded measurable function $f$
and on a probability measure $\nu$ on $\mathbb R^d$ by
\[
 P_tf(x):=\int f(y)\,P_t(x,\dd y)=\mathbb Ef(Y_t^x),\qquad
 \nu P_t:=\int P_t(x,\cdot)\,\nu(\dd x).
\]
For a probability measure $\nu$, we denote by $Y^\nu$ the solution of
\eqref{dif:sde} with $\Law(Y_0^\nu)=\nu$ and $Y_0^\nu$ independent of $W$.
Then $\Law(Y_t^\nu)=\nu P_t$. On an
enlarged probability space, for each $n$, let $W^{(n)}$ be a Brownian
motion independent of $\mathcal F_n$, and denote by $Y^{(n)}$ the solution
of \eqref{dif:sde} driven by $W^{(n)}$ with $Y_0^{(n)}=X_n$. For
$\bar\gamma_n\equiv0$ and $\bar q_n\equiv1/\kappa$, we have
$\Law(Y_t^{n,x})=\Law(Y_t^x)$ for all $n$ and $t\ge0$.

\begin{theorem}\label{dif:theorem}
Suppose that Assumption~\ref{dif:assumptions} and \eqref{dif:schedule} hold. If $\lim_{n\to\infty}x_n=x$, then for every
$T<\infty$,
\[
 \widehat X^{n,x_n}\wto Y^x \quad \text{in}\quad  C([0,T];\mathbb R^d)
 \quad\text{as }n\to\infty.
\]
\end{theorem}

\begin{corollary}\label{dif:uniform-corollary}
Under the assumptions of Theorem~\ref{dif:theorem}, for every $T<\infty$,
every compact $K\subset\mathbb R^d$, and every bounded continuous
$F:C([0,T];\mathbb R^d)\to\mathbb R$ and $g:\mathbb R^d\to\mathbb R$,
\begin{equation}\label{dif:uniform-path}
 \lim_{n\to\infty}\sup_{x\in K}
 \left|\mathbb EF(\widehat X^{n,x})-\mathbb EF(Y^x)\right|=0,
\end{equation}
\begin{equation}\label{dif:uniform-semigroup}
 \lim_{n\to\infty}\sup_{x\in K}\sup_{0\le t\le T}
 \left|\mathbb Eg(\widehat X^{n,x}(t))-
       \mathbb Eg(Y_t^x)\right|=0.
\end{equation}
\end{corollary}

We now restart from the random iterate $X_n$. The metric
$d_{\mathrm{BL},T}$ is defined in Section~\ref{ti:path-subsection}.

\begin{corollary}
\label{fwd:theorem}
Suppose that Assumption~\ref{dif:assumptions} and \eqref{dif:schedule} hold and that the laws
of $(X_n)$ are tight. Then for every $T>0$,
\begin{equation}\label{fwd:unconditional-approximation}
 \lim_{n\to\infty}d_{\mathrm{BL},T}\left(
 \Law(\widehat X(t_n+\cdot)|_{[0,T]}),
 \Law(Y^{(n)}|_{[0,T]})\right)=0.
\end{equation}
If, in addition, $\Law(X_n)\wto\nu$, then
\begin{equation}\label{fwd:convergent-initial-laws}
 \widehat X(t_n+\cdot)|_{[0,T]}\wto Y^\nu|_{[0,T]}
 \quad\text{in } C([0,T];\mathbb R^d) \text{ as }n\to\infty.
\end{equation}
\end{corollary}

Proposition~\ref{fwd:stability} below gives a sufficient condition for
tightness.

\label{long:homogeneous}

Under \eqref{dif:schedule}, Theorem~\ref{long:general}(i) takes the
following form for \eqref{dif:sde}.

\begin{corollary}\label{long:agreement}
Suppose that Assumption~\ref{dif:assumptions} and \eqref{dif:schedule} hold and that the laws
of $(X_n)$ are tight. Suppose that there exists a probability measure $\pi$ such that for
every compact $K\subset\mathbb R^d$,
\begin{equation}\label{long:compact-attraction}
 \lim_{t\to\infty}\sup_{x\in K}
 d_{\mathrm{BL}}\bigl(\Law(Y_t^x),\pi\bigr)=0.
\end{equation}
Then $\pi$ is the unique invariant probability measure of
\eqref{dif:sde}, and for every probability measure $\nu$,
\[
 \Law(X_n)\wto\pi,
 \qquad
 \Law(Y_t^\nu)\wto\pi.
\]
Moreover, for every $S<\infty$,
\begin{equation}\label{long:stationary-window}
 \widehat X(t_n+\cdot)|_{[0,S]}
 \wto Y^\pi|_{[0,S]}
 \quad\text{in } C([0,S];\mathbb R^d)\text{ as }n\to\infty.
\end{equation}
\end{corollary}

The following proposition gives sufficient conditions for the two
hypotheses of Corollary~\ref{long:agreement}: the tightness of the laws
of $(X_n)$ and the convergence \eqref{long:compact-attraction}.

\begin{proposition}
\label{fwd:stability}
Suppose that Assumption~\ref{dif:assumptions} and \eqref{dif:schedule} hold
and that $\mathbb E|X_1|^2<\infty$. Suppose that there exist $m>0$ and
$M,v_0,v_1\ge0$ such that for all $x\in\mathbb R^d$,
\begin{equation}
 \langle x,\nabla U(x)\rangle\ge m|x|^2-M,
 \qquad v(x)\le v_0+v_1|x|^2,
 \label{fwd:dissipativity}
\end{equation}
and that $2m-dv_1/(2\kappa)>0$.
\begin{enumerate}[(i)]
 \item Then $\sup_{n\ge1}\mathbb E|X_n|^2<\infty$. In particular, the
 laws of $(X_n)$ are tight.
 \item If, in addition, $v(x)>0$ for all $x\in\mathbb R^d$, then
 \eqref{dif:sde} has a unique invariant probability measure $\pi$ with
 $\int|x|^2\pi(\dd x)<\infty$, there exist $C,c>0$ such that
 \[
  d_{\mathrm{BL}}(\Law(Y_t^x),\pi)\le C(1+|x|^2)e^{-ct},
  \qquad x\in\mathbb R^d,\ t\ge0,
 \]
 and the conclusions of Corollary~\ref{long:agreement} hold.
\end{enumerate}
\end{proposition}

If $v$ is bounded, one may take $v_1=0$, and the condition
$2m-dv_1/(2\kappa)>0$ holds for every $\kappa>0$. If $v$ grows
quadratically, it holds for $\kappa>dv_1/(4m)$. 

The following corollary gives a rate for the
convergence of the iterates to the invariant distribution $\pi$ in
Proposition~\ref{fwd:stability}(ii).

\begin{corollary}
\label{long:two-error}
Suppose that the hypotheses of Proposition~\ref{fwd:stability}(ii) and
Assumption~\ref{qt:smooth-factor} hold, and let $R_n(T)$ be
as in Theorem~\ref{ti:theorem} with $\bar\gamma_n\equiv0$ and
$\bar q_n\equiv1/\kappa$, and $c$ as in Proposition~\ref{fwd:stability}(ii).
Then there exists $C\ge0$ such that for all $n$ and $T>0$ with
$t_n\ge T$ and $n':=\max\{j\ge1:t_j\le t_n-T\}\ge N_0$,
\[
 d_{\mathrm{BL}}(\Law(X_n),\pi)
 \le C\,R_{n'}(T+1)^{1/3}+Ce^{-cT}.
\]
\end{corollary}

For constant variance $v\equiv v_0>0$, \eqref{dif:sde} is the
overdamped Langevin dynamics, and its invariant distribution $\pi$ in
Proposition~\ref{fwd:stability}(ii) is the Gibbs distribution
\begin{equation}\label{opt:gibbs}
 \pi(\dd x)\propto\exp\!\left(-\frac{4\kappa}{v_0}U(x)\right)\dd x,
\end{equation}
 see, e.g.,
\citep[Chapter~4]{pavliotis2014stochastic} and
\citep{raginsky2017nonconvex}.

Thus the iterates approximately sample from the Gibbs
distribution at temperature $v_0/(4\kappa)$, which is set by the
observation noise and the ratio $\kappa$. This distribution does
not concentrate at the minimizers of $U$. To obtain convergence to a
minimizer, we anneal over time (Section~\ref{sc:annealing}) or
let the observation variance vanish at the minimizers
(Section~\ref{sec:vanishing-variance}).

\subsection{An annealing diffusion}
\label{sc:annealing}

A classical way to obtain convergence to the global minimizers of $U$
in the literature is simulated annealing, in which the noise level decreases
slowly to zero \citep{geman1986diffusions,chiang1987diffusions}.
Our framework covers simulated annealing without adding noise to
ZOSGD. The noise level of the SDE \eqref{ti:sde} is set by the ratio
$a_n/\gamma_n$, and in case~\ref{sc:case-annealing} this ratio decreases
to zero at the rate $1/\log t_n$. For constant variance $v\equiv v_0$,
the SDE \eqref{ti:sde} with $\bar\gamma=0$, started at time $0$, is then
\[
 \dd Y_t=-\nabla U(Y_t)\dd t+\sqrt{\frac{v_0}{2b\log(e+t)}}\dd W_t.
\]
After the time shift $t\mapsto t+e$, this is the annealing diffusion
of \citet{chiang1987diffusions}. Thus the observation noise of ZOSGD
itself performs the annealing.

\citet{chiang1987diffusions} prove that this diffusion converges to the global
minimizers of $U$ if $v_0/(2b)>C_0$. Here, in the normalization
of~\citep{gelfand1991recursive},
\[
 V(x,y):=\lim_{t\to\infty}\inf_{\substack{\phi(0)=x\\ \phi(t)=y}}
 \frac12\int_0^t|\dot\phi(s)+\nabla U(\phi(s))|^2\dd s,
\]
\[
 C_0:=\frac32\sup_{\nabla U(x) = \nabla U(y) = 0}\bigl\{V(x,y)-2(U(y)-\min U)\bigr\},
\]
where the infimum is over absolutely continuous paths. By
Theorem~\ref{long:general}, the ZOSGD iterates inherit this convergence:
under the conditions of \citet{chiang1987diffusions}, they converge to the global
minimizers of $U$.

\begin{corollary}\label{sc:annealing-limit}
Suppose that Assumptions~\ref{dif:assumptions}
and~\ref{qt:smooth-factor} hold with $v\equiv v_0>0$, that
$\mathbb E|X_1|^2<\infty$, and that there exist $m>0$ and $M\ge0$ such
that $\langle x,\nabla U(x)\rangle\ge m|x|^2-M$ for all
$x\in\mathbb R^d$. Suppose also that the probability measures with
densities proportional to $\exp(-2U/\varepsilon^2)$ converge weakly to a
probability measure $\pi$ as $\varepsilon\downarrow0$. Let $(a_n)$ and
$(\gamma_n)$ be as in case~\ref{sc:case-annealing}. If
$v_0/(2b)>C_0$, then $\pi$ is supported on $\argmin U$,
$\Law(X_n)\wto\pi$, and $\dist(X_n,\argmin U)\to0$ in probability.
\end{corollary}

The proof applies Theorem~\ref{long:general}(ii) with $T_n$ of order
$t_n^{2/3}$, the window length on which the diffusion approaches $\pi$
\citep[Lemma~1]{gelfand1991recursive}.

\subsection{Variance vanishing at the minimizer}
\label{sec:vanishing-variance}
If the observation variance vanishes at the minimizers of $U$, the
annealing of Section~\ref{sc:annealing} is not needed. The ZOSGD
iterates converge to the minimizers with the scaling \eqref{dif:schedule}
of the time-homogeneous SDE, provided that the observation variance is
bounded by a multiple of the objective gap and that $U$ satisfies the PL
condition.

\begin{assumption}\label{pl:assumption}
There exist $\mu>0$ and
$c\ge0$ such that, with $V=U-\min U$, for all $x\in\mathbb R^d$,
\begin{equation}\label{eq:discrete-pl}
 |\nabla U(x)|^2\ge 2\mu V(x),
\end{equation}
\begin{equation}\label{eq:discrete-relative-variance}
 v(x)\le cV(x),
 \qquad
 \rho:=2\mu-\frac{Ldc}{4\kappa}>0.
\end{equation}
\end{assumption}

The inequality \eqref{eq:discrete-pl} is the PL condition, which is
standard in optimization and allows nonconvex objectives
\citep{karimi2020linear}; \eqref{eq:discrete-relative-variance} makes the
observation variance vanish at the minimizers. We first show
that the SDE \eqref{dif:sde} converges to the minimizers
(Theorem~\ref{opt:pl}), and then that the iterates do too, with rates,
by the same Lyapunov argument applied to the recursion
(Theorem~\ref{thm:discrete-pl}). When the minimizer $x_*$ is unique,
Theorem~\ref{opt:pl} gives \eqref{long:compact-attraction} with $\pi$
the point mass at $x_*$, in agreement with
Corollary~\ref{long:agreement}. For bounded variance,
estimates of the type of Theorem~\ref{opt:pl} are standard; see \citet[Theorem~3]{orvieto2019continuous} and \citet{maulen2025sde}.

\begin{theorem}
\label{opt:pl}
Suppose that Assumptions~\ref{dif:assumptions} and~\ref{pl:assumption} hold, and let $Y$ solve
\eqref{dif:sde} with $\mathbb E|Y_0|^2<\infty$. Then
\begin{equation}
\mathbb EV(Y_t)\le e^{-\rho t}\mathbb EV(Y_0),\qquad t\ge0.
\label{opt:pl-bound}
\end{equation}
Moreover, there exists a random variable $Y_\infty\in\argmin U$ such that
$Y_t\to Y_\infty$ almost surely and in $L^2$, and
\begin{equation}
\mathbb E|Y_t-Y_\infty|^2
\le\mathbb EV(Y_0)
\left(\frac{2\sqrt{2L}}\rho+\sqrt{\frac{dc}{2\kappa\rho}}\right)^2
e^{-\rho t}.
\label{opt:path-bound}
\end{equation}
\end{theorem}

\begin{theorem}\label{thm:discrete-pl}
Suppose that Assumptions~\ref{dif:assumptions} and~\ref{pl:assumption} and \eqref{dif:schedule} hold and that
$\mathbb E|X_1|^2<\infty$. Then $\lim_{n\to\infty}\mathbb EV(X_n)=0$, and for every $0<\theta<\rho$
there exist $C_\theta\ge0$ and $N_\theta\in\mathbb N$ such that for all
$n\ge N_\theta$,
\begin{equation}\label{eq:discrete-general-rate}
 \mathbb EV(X_n)
 \le e^{-\theta(t_n-t_{N_\theta})}\mathbb EV(X_{N_\theta})
 +C_\theta\sum_{j=N_\theta}^{n-1}a_j^2
       e^{-\theta(t_n-t_{j+1})}.
\end{equation}
If $\sum_n a_n^2<\infty$, then $V(X_n)\to0$ almost surely. If $a_n=A/n$
for all large $n$, where $A>0$, then for every $0<\beta<\min\{A\rho,1\}$
there exist $C_\beta\ge0$ and $N_\beta\in\mathbb N$ such that
\begin{equation}\label{eq:discrete-harmonic-rate}
 \mathbb EV(X_n)\le C_\beta n^{-\beta},\qquad n\ge N_\beta.
\end{equation}
\end{theorem}
When the minimizer is unique, the objective gap controls the distance to
the minimizer~\citep[Theorem~2]{karimi2020linear}.

\begin{corollary}
\label{long:unique-optimizer}
Suppose that Assumptions~\ref{dif:assumptions} and~\ref{pl:assumption} and \eqref{dif:schedule} hold, that
$\mathbb E|X_1|^2<\infty$, and that $U$ has a unique global minimizer
$x_*$. Then $X_n\to x_*$ in $L^2$, and for every $0<\theta<\rho$ there
exist $C_\theta\ge0$ and $N_\theta\in\mathbb N$ such that for all
$n\ge N_\theta$,
\begin{equation}\label{long:unique-general-rate}
 \mathbb E|X_n-x_*|^2
 \le\frac2\mu\left\{
 e^{-\theta(t_n-t_{N_\theta})}\mathbb EV(X_{N_\theta})
 +C_\theta\sum_{j=N_\theta}^{n-1}a_j^2
       e^{-\theta(t_n-t_{j+1})}\right\}.
\end{equation}
If $\sum_n a_n^2<\infty$, then $X_n\to x_*$ almost surely. If
$\mathbb E|Y_0|^2<\infty$, then $Y_t\to x_*$ almost surely and in $L^2$,
and
\[
 \mathbb E|Y_t-x_*|^2
  \le\frac{2}{\mu}e^{-\rho t}\,\mathbb EV(Y_0).
\]
\end{corollary}

If $a_n=A/n$ for all large $n$, Theorem~\ref{thm:discrete-pl} and
quadratic growth give,
for every $0<\beta<\min\{A\rho,1\}$, a constant $C_\beta$ such that
$\mathbb E|X_n-x_*|^2\le C_\beta n^{-\beta}$ for all large $n$. For an
$m$-strongly convex quadratic $U$ minimized at $x_*$, the variance
$v(x)=c_0|x-x_*|^2$ with $c_0\ge0$ satisfies
$v\le(2c_0/m)V$.

\section{Conclusion}
\label{sec:conclusion}
In this paper, we develop a continuous-time diffusion approximation framework for the two-point zeroth-order stochastic gradient descent (ZOSGD) algorithm~\eqref{dif:recursion} with state-dependent observation noise. By tracking the iterates along the effective runtime clock $t_n = \sum_{j<n} a_j$, we approximate ZOSGD by a time-inhomogeneous stochastic differential equation (SDE)~\eqref{ti:sde} whose drift incorporates both the objective gradient $\nabla U$ and the leading-order smoothing bias $\frac{\bar\gamma_n(t)}{2}\nabla\Delta U$, and whose diffusion coefficient arises endogenously from the observation variance $v$ scaled by the step-to-perturbation ratio $q_n(t) = a_{k_n(t)}/\gamma_{k_n(t)}$ without injecting external artificial noise. We establish non-asymptotic finite-horizon error bounds between the marginal laws of ZOSGD and the approximating SDE, and prove weak path-space convergence in $C([0,T];\mathbb R^d)$. Bridging finite-time accuracy to asymptotic behavior via a three-error decomposition over both fixed and growing time horizons, we invert this correspondence to construct step sizes $a_n$ and perturbation radius $\sqrt{\gamma_n}$ that steer ZOSGD to prescribed continuous-time limits: gradient flow, overdamped Langevin dynamics, or simulated annealing, under which, ZOSGD would converge to their respective limit.

The results in this paper serve both algorithmic design in practice and theoretical analysis of zeroth-order methods. In black-box and simulation-based optimization---where evaluations are expensive, noisy, and often stopped early before asymptotic regimes take hold---the finite-horizon bounds and time-inhomogeneous SDE reveal how the interaction between $a_n$ and $\gamma_n$ governs transient bias, variance amplification, and finite-time oscillations that classical ODE limits fail to capture. Conversely, the bidirectional scaling rule~\eqref{intro:design} provides a principled recipe for hyperparameter tuning: practitioners can select a target continuous-time dynamics suited to their task---deterministic descent for local optimization, overdamped Langevin dynamics for posterior sampling, or slow logarithmic cooling for global exploration using only intrinsic evaluation noise---and directly deduce the corresponding schedules $(a_n, \sqrt{\gamma_n})$.

Several limitations of our current analysis suggest natural directions for future research. First, our analysis requires high-order smoothness of the objective function, and hence, it remains unknown for less smooth or nonsmooth case. Second, our finite-time convergence bounds are formulated in the $d_3$ and bounded Lipschitz metrics, incurring a $R_n(T)^{1/3}$ exponent from smoothing in $d_{\rm BL}$. Investigating whether coupling constructions or higher-order weak expansions yield sharper exponents or bounds in Wasserstein and total variation distances would further strengthen non-asymptotic guarantees.

\appendix

\section{One-step estimates}\label{app:one-step}

For $\gamma>0$, $x,z\in\mathbb R^d$ and $Z\sim\mathcal N(0,I_d)$, we define
\[
 U_\gamma(x):=\mathbb E[U(x+\sqrt\gamma Z)],\qquad
 G_\gamma(x,z):=\frac{z}{2\sqrt\gamma}
 \bigl(U(x+\sqrt\gamma z)-U(x-\sqrt\gamma z)\bigr).
\]
Then \eqref{dif:recursion} reads
\[
 X_{n+1}=X_n-a_nG_{\gamma_n}(X_n,Z_n)
 +\frac{a_n}{2\sqrt{\gamma_n}}Z_n(\eta_n^--\eta_n^+).
\]

Throughout the appendices, we define $\Delta_j:=X_{j+1}-X_j$ and
\[
 \Gamma_\gamma(x):=\mathbb E_Z\left[
 ZZ^\top\{v(x+\sqrt\gamma Z)+v(x-\sqrt\gamma Z)\}\right],
\]
where $\mathbb E_Z$ denotes expectation over $Z\sim\mathcal N(0,I_d)$. We write
$\mathbb E_x$ for the conditional expectation given $X_j=x$,
and define  $h_n:=\sup_{j\ge n}a_j$.

\begin{lemma}\label{dif:characteristics}
Suppose that Assumption~\ref{dif:assumptions} holds. Then for every $R<\infty$,
\begin{equation}\label{dif:covariance-limit}
 \lim_{\gamma\downarrow0}\sup_{|x|\le R}\|\Gamma_\gamma(x)-2v(x)I_d\|=0.
\end{equation}
Moreover,
\begin{align}
 \mathbb E[\Delta_j\mid\mathcal F_j]
 &=-a_j\nabla U_{\gamma_j}(X_j),\label{dif:mean}\\
 \frac1{a_j}\mathbb E[\Delta_j\Delta_j^\top\mid\mathcal F_j]
 &=a_j\mathbb E_Z[G_{\gamma_j}(X_j,Z)G_{\gamma_j}(X_j,Z)^\top]
   +\frac{a_j}{4\gamma_j}\Gamma_{\gamma_j}(X_j).
 \label{dif:raw-second}
\end{align}

If Assumption~\ref{ass:schedule} holds, then there exists $C\ge0$, depending only
on $d$, $p$, the constants in Assumption~\ref{dif:assumptions} and
$|\nabla U(0)|$, such that for all $j\ge N_0$ and all $x$,
\begin{equation}\label{ti:moments}
 |\mathbb E_x\Delta_j|\le Ca_j(1+|x|),\quad
 \mathbb E_x|\Delta_j|^2\le C(a_j^2+a_j^2/\gamma_j)(1+|x|^2),\quad
 \mathbb E_x|\Delta_j|^p\le C(a_j^p+(a_j^2/\gamma_j)^{p/2})(1+|x|^p).
\end{equation}

If \eqref{dif:schedule} holds, then there exists $C\ge0$ such that for
all large $j$ and all $x$,
\begin{equation}
 |\mathbb E_x\Delta_j|\le Ca_j(1+|x|),\quad
 \mathbb E_x|\Delta_j|^2\le Ca_j(1+|x|^2),\quad
 \mathbb E_x|\Delta_j|^p\le Ca_j^{p/2}(1+|x|^p).
 \label{dif:increment-moments}
\end{equation}
\end{lemma}

\begin{proof}
Throughout this proof, $C$ denotes a generic constant depending only on $d$, $p$, the constants in Assumption~\ref{dif:assumptions} and $|\nabla U(0)|$, which may change from line to line.
Define $\zeta_j:=\eta_j^--\eta_j^+$, so that
\[
 \Delta_j=-a_jG_{\gamma_j}(X_j,Z_j)+\frac{\sqrt{a_j^2/\gamma_j}}{2}\,Z_j\zeta_j.
\]
By \eqref{dif:conditional-kernel},
\[
 \mathbb E[\zeta_j\mid\mathcal H_j]=0,\qquad
 \mathbb E[\zeta_j^2\mid\mathcal H_j]
 =v(X_j+\sqrt{\gamma_j}Z_j)+v(X_j-\sqrt{\gamma_j}Z_j).
\]
Conditioning on $\mathcal H_j$, we have $\mathbb E[Z_j\zeta_j\mid\mathcal F_j]=0$ and $\mathbb E[G_{\gamma_j}(X_j,Z_j)(Z_j\zeta_j)^\top\mid\mathcal F_j]=0$. By symmetry of $Z\sim\mathcal N(0,I_d)$ and Gaussian integration by parts,
\[
 \mathbb E_Z G_\gamma(x,Z)=\mathbb E_Z\left[\frac{Z}{\sqrt\gamma}U(x+\sqrt\gamma Z)\right]
 =\mathbb E_Z[\nabla U(x+\sqrt\gamma Z)]=\nabla U_\gamma(x),
\]
and Assumption~\ref{dif:assumptions}(1) gives
\begin{equation}\label{dif:bias}
 |\nabla U_\gamma(x)-\nabla U(x)|
 \le L\sqrt\gamma\,\mathbb E|Z|.
\end{equation}
Expanding $\mathbb E[\Delta_j\mid\mathcal F_j]$ and $\mathbb E[\Delta_j\Delta_j^\top\mid\mathcal F_j]$ yields \eqref{dif:mean}--\eqref{dif:raw-second}.

Since $G_\gamma(x,Z)=\frac12ZZ^\top\int_{-1}^1\nabla U(x+r\sqrt\gamma Z)\dd r$ and $|\nabla U(y)|\le C(1+|y|)$ by Assumption~\ref{dif:assumptions}(1), we have
\begin{equation}\label{dif:estimator-moments}
 \mathbb E_Z|G_\gamma(x,Z)|^q\le C(1+|x|^q),
 \qquad q\in\{2,p\},\quad 0<\gamma\le1.
\end{equation}
By \eqref{dif:kernel-moments}, \eqref{dif:conditional-kernel} and $|y-y'|^q\le 2^{q-1}(|y|^q+|y'|^q)$, conditioning on $Z_j$, we obtain
\[
 \mathbb E_x|Z_j\zeta_j|^q\le C(1+|x|^q),
 \qquad q\in\{2,p\},\quad 0<\gamma_j\le1.
\]
Under Assumption~\ref{ass:schedule}, $\gamma_j\le1$ for $j\ge N_0$, so \eqref{dif:mean}, \eqref{dif:estimator-moments}, the bound above and the linear growth of $\nabla U$ yield \eqref{ti:moments}. Under \eqref{dif:schedule}, $a_j\le1$ and $a_j^2/\gamma_j\le(2/\kappa)a_j$ for $j\ge N_0$, so \eqref{ti:moments} implies \eqref{dif:increment-moments}.

For \eqref{dif:covariance-limit}, fix $R<\infty$ and $B>0$. Since $v(y)\le C(1+|y|^2)$ by Assumption~\ref{dif:assumptions}(3), for $|x|\le R$ and $0<\gamma\le1$,
\begin{align*}
 \|\Gamma_\gamma(x)-2v(x)I_d\|
 &\le \mathbb E_Z\!\left[|Z|^2\bigl(|v(x+\sqrt\gamma Z)-v(x)|+|v(x-\sqrt\gamma Z)-v(x)|\bigr)\mathbf 1_{\{|Z|\le B\}}\right]\\
 &\quad + C_R\,\mathbb E_Z\!\left[|Z|^2(1+|Z|^2)\mathbf 1_{\{|Z|>B\}}\right].
\end{align*}
By uniform continuity of $v$ on compact sets, the first term vanishes as $\gamma\downarrow0$ uniformly over $|x|\le R$; letting $B\to\infty$ then proves \eqref{dif:covariance-limit}.
\end{proof}

\begin{lemma}\label{dif:moments-containment}
Suppose that Assumption~\ref{dif:assumptions} and \eqref{dif:schedule} hold. For every compact
$K\subset\mathbb R^d$ and $T<\infty$, there exist $n_0$ and $C_{K,T}$
such that
\begin{equation}\label{dif:window-moment}
 \sup_{n\ge n_0}\sup_{x\in K}
 \max_{n\le j\le k_n(T)+1}
 \mathbb E(1+|X_j^{n,x}|^2)^{p/2}\le C_{K,T}.
\end{equation}
Moreover, for $R>\sup_{x\in K}|x|$ and
$\tau_R^{n,x}:=\inf\{j\ge n:|X_j^{n,x}|\ge R\}$,
\begin{equation}\label{dif:exit-bound}
 \sup_{n\ge n_0}\sup_{x\in K}
 \mathbb P(\tau_R^{n,x}\le k_n(T)+1)
 \le\frac{C_{K,T}}{1+R^2}.
\end{equation}
\end{lemma}

\begin{proof}
Define $\Phi_q(x):=(1+|x|^2)^{q/2}$. Since $2<p\le3$, by Taylor's formula, we have
\[
 \Phi_p(x+u)\le \Phi_p(x)+\nabla\Phi_p(x)\cdot u
 +C(1+|x|)^{p-2}|u|^2+C|u|^p,
\]
and the same inequality holds for $q=2$ without the last term. Using $|\nabla\Phi_q(x)|\le C(1+|x|)^{q-1}$, \eqref{dif:increment-moments} and $a_j^{p/2}\le a_j$ (for $a_j\le1$), we obtain, for $q\in\{2,p\}$ and all $j\ge n_0$ (with $n_0\ge N_0$ large enough for \eqref{dif:increment-moments}),
\begin{equation*}
 \mathbb E[\Phi_q(X_{j+1}^{n,x})\mid\mathcal F_j]\le(1+Ca_j)\Phi_q(X_j^{n,x}).
\end{equation*}
Since $\sum_{j=n}^{k_n(T)}a_j\le T+h_n$, discrete Gronwall yields \eqref{dif:window-moment}.

For \eqref{dif:exit-bound}, set $\tau:=\tau_R^{n,x}$ and $X_j^\tau:=X_{j\wedge\tau}^{n,x}$. Since $X_{j+1}^\tau-X_j^\tau=\mathbf 1_{\{j<\tau\}}\Delta_j$ with $\mathbf 1_{\{j<\tau\}}\in\mathcal F_j$, the same estimate for $q=2$ gives
\[
 \mathbb E[\Phi_2(X_{j+1}^\tau)\mid\mathcal F_j]\le(1+Ca_j)\Phi_2(X_j^\tau),
 \qquad n\le j\le k_n(T),
\]
so $\mathbb E\Phi_2(X_{k_n(T)+1}^\tau)\le C_{K,T}$ uniformly over $n\ge n_0$ and $x\in K$. On $\{\tau\le k_n(T)+1\}$ we have $|X_{k_n(T)+1}^\tau|\ge R$, so Markov's inequality yields \eqref{dif:exit-bound}.
\end{proof}

\section{Proofs for Section~\ref{sec:diffusion}}\label{app:section3}

\subsection{Proof of Theorem~\ref{ti:theorem}}

\begin{proof}
Throughout this proof, $C$ denotes a generic constant depending only on the quantities listed in Theorem~\ref{ti:theorem}, which may change from line to line. Fix $n\ge N_0$, and write $s_j:=s_j^{(n)}$, $\bar\gamma:=\bar\gamma_n$ and $\bar q:=\bar q_n$. For $0\le u\le t$, denote by $Y^{u,x}$ the solution of \eqref{ti:sde} started from $x$ at time $u$, and define $P_{u,t}f(x):=\mathbb Ef(Y_t^{u,x})$, so that $P_{0,t}f(x)=\mathbb Ef(Y_t^{n,x})$. Define
\[
 A(u,t):=\int_u^t(1+\bar\gamma(r)+\bar q(r))\dd r,\qquad
 \ell_j:=a_j+a_j^2/\gamma_j,\qquad
 B_n:=\sum_{j=n}^{k_n(T)}\ell_j,
\]
\[
 \mathcal E:=\int_{0}^{T}\bigl(|\gamma_{k_n(r)}-\bar\gamma(r)|+|q_n(r)-\bar q(r)|\bigr)\dd r,
 \qquad
 \beta_r:=\nabla U+\frac{\bar\gamma(r)}2\nabla\Delta U.
\]
By Assumption~\ref{qt:smooth-factor}(1) (and bounded  derivatives of order $ 5$ and $ 6 $ of $U$ when $\bar\gamma\not\equiv0$),
\begin{equation}\label{qt:beta-bounds}
 |\beta_r(x)|\le C(1+\bar\gamma(r))(1+|x|),\qquad
 \sup_x\|D^k\beta_r(x)\|\le C(1+\bar\gamma(r))\quad(1\le k\le3).
\end{equation}
If $\ell_j>1$ for some $n\le j\le k_n(T)$, then $R_n(T)>1$ and \eqref{ti:d3}--\eqref{ti:bl} hold for $C\ge2$ since $d_3,d_{\rm BL}\le2$. We therefore assume $\ell_j\le1$ for $n\le j\le k_n(T)$.

\paragraph{Auxiliary diffusion and derivatives of the transition operators.}
Consider the SDE driven by a $d'$-dimensional Brownian motion $\widetilde W$,
\[
 \dd\widetilde Y_t=-\beta_t(\widetilde Y_t)\dd t+\sqrt{\bar q(t)}\,S(\widetilde Y_t)\dd\widetilde W_t,
 \qquad \widetilde Y_u=x.
\]
By \eqref{qt:beta-bounds} and Assumption~\ref{qt:smooth-factor}(2), Picard iteration and Gronwall's inequality with the measure $(1+\bar\gamma(t)+\bar q(t))\dd t$ yield a unique strong solution. Its generator is
\[
 \mathcal L_tf=-\beta_t\cdot\nabla f+\tfrac12\bar q(t)SS^\top:D^2f
 =-\beta_t\cdot\nabla f+\frac{\bar q(t)v}{4}\Delta f,
\]
which coincides with the generator of \eqref{ti:sde}. By uniqueness of the martingale problem, $\Law(\widetilde Y_t)=\Law(Y_t^{u,x})$, so we identify $Y^{u,x}$ with $\widetilde Y$ below.

We next show that for all $0\le u\le t$ and $f\in C_b^3(\mathbb R^d)$,
\begin{equation}
 \|P_{u,t}f\|_{3,\infty}\le Ce^{CA(u,t)}\|f\|_{3,\infty}.
 \label{qt:semigroup}
\end{equation}
By \eqref{qt:beta-bounds} and Assumption~\ref{qt:smooth-factor}(2), the drift and
diffusion coefficients of \eqref{ti:sde} are three times differentiable in $x$, with
derivatives of orders $1,2,3$ bounded by $C(1+\bar\gamma(r))$ and $C\sqrt{\bar q(r)}$,
respectively. By the standard argument for differentiability with respect to the initial
data (see, e.g., \cite[Chapter 5]{friedman1975stochastic}), the map
$x\mapsto Y_t^{u,x}$ is three times differentiable,
and its derivatives solve the linearized equations. Applying the
Burkholder--Davis--Gundy inequality and Gronwall's inequality with the measure
$(1+\bar\gamma(r)+\bar q(r))\dd r$ to these equations, successively for $k=1,2,3$, yields, for every $ \alpha \ge 2$,
\[
 \sup_x\mathbb E\sup_{u\le r\le t}\|D_x^kY_r^{u,x}\|^\alpha\le C_\alpha e^{C_\alpha A(u,t)}.
\]
Differentiating $P_{u,t}f(x)=\mathbb Ef(Y_t^{u,x})$ under the expectation and applying
the chain rule and H\"older's inequality yields \eqref{qt:semigroup}.

\paragraph{Moment bounds.}
By \eqref{ti:moments}, $\ell_j\le1$ and the Taylor inequality for $\Phi_p(x):=(1+|x|^2)^{p/2}$ in the proof of Lemma~\ref{dif:moments-containment}, we have $\mathbb E_x\Phi_p(x+\Delta_j)\le(1+C\ell_j)\Phi_p(x)$ for $n\le j\le k_n(T)$. Iterating, we obtain
\begin{equation}
 \max_{n\le j\le k_n(T)+1}\mathbb E(1+|X_j^{n,x}|^2)^{p/2}
 \le e^{CB_n}(1+|x|^2)^{p/2}.
 \label{qt:chain-moment}
\end{equation}
For the SDE, \eqref{qt:beta-bounds}, Assumption~\ref{qt:smooth-factor}(2), and the Burkholder--Davis--Gundy and Gronwall inequalities yield, for all $0\le u\le t$,
\[
 \mathbb E(1+|Y_t^{u,x}|^2)^{p/2}\le e^{CA(u,t)}(1+|x|^2)^{p/2},
\]
and, whenever $A(u,t)\le3$ (and likewise with $p$ replaced by $2$),
\begin{equation}
 \mathbb E\sup_{u\le r\le t}|Y_r^{u,x}-x|^p
 \le CA(u,t)^{p/2}(1+|x|^2)^{p/2},
 \qquad
 \sup_{u\le r\le t}\mathbb E(1+|Y_r^{u,x}|^2)^{p/2}
 \le C(1+|x|^2)^{p/2}.
 \label{qt:sde-moment}
\end{equation}

\paragraph{One-step expansions.}
Fix $n\le j\le k_n(T)$. Since $\sqrt v$ is globally Lipschitz, $|v(x+z)-v(x)|\le C|z|(1+|x|)+C|z|^2$, whence
\[
 \|\Gamma_\gamma(x)-2v(x)I_d\|\le C\sqrt\gamma(1+|x|)+C\gamma,
 \qquad 0<\gamma\le1.
\]
Using \eqref{dif:mean}, \eqref{dif:raw-second}, \eqref{dif:estimator-moments}, and $\ell_j\le1$, we obtain
\begin{align}
 \mathbb E_x\Delta_j+a_j\nabla U_{\gamma_j}(x)&=0,
 \notag\\
 \Bigl\|\mathbb E_x[\Delta_j\Delta_j^\top]-\frac{(a_j^2/\gamma_j) v(x)}{2}I_d\Bigr\|
 &\le C\ell_j^{3/2}(1+|x|^2).
 \label{qt:characteristics}
\end{align}
For $f\in C_b^3(\mathbb R^d)$, the third-order Taylor bound for $|z|\le1$ (with $p\le3$) and the second-order integral remainder for $|z|>1$ give
\begin{equation}
 |f(x+z)-f(x)-Df(x)z-\tfrac12D^2f(x)[z,z]|
 \le C\|f\|_{3,\infty}|z|^p.
 \label{qt:taylor}
\end{equation}
Combining \eqref{ti:moments}, \eqref{qt:characteristics} and \eqref{qt:taylor} with $\ell_j\le1$ and $p=2+\delta\le3$ yields
\begin{equation}
 \Bigl|\E_x[f(x+\Delta_j)]-f(x)+a_j\nabla U_{\gamma_j}(x)\cdot\nabla f(x)
   -\frac{(a_j^2/\gamma_j)v(x)}4\Delta f(x)\Bigr|
 \le C\|f\|_{3,\infty}(1+|x|^2)^{p/2}\ell_j^{1+\delta/2}.
 \label{qt:chain-local}
\end{equation}

Similarly, let $0\le u\le t$ with $A:=A(u,t)\le3$, and write $Y:=Y^{u,x}$. By \eqref{qt:beta-bounds} and \eqref{qt:sde-moment},
\[
 \Bigl|\mathbb E(Y_t-x)+\int_u^t\beta_r(x)\dd r\Bigr|
 \le C\int_u^t(1+\bar\gamma(r))\mathbb E|Y_r-x|\dd r
 \le CA^{3/2}(1+|x|).
\]
By It\^o's product formula,
\[
 \mathbb E[(Y_t-x)(Y_t-x)^\top]
 =\int_u^t\mathbb E\bigl\{\bar q(r)SS^\top(Y_r)-(Y_r-x)\beta_r(Y_r)^\top
  -\beta_r(Y_r)(Y_r-x)^\top\bigr\}\dd r.
\]
Since $\|SS^\top(y)-SS^\top(x)\|\le C|y-x|(1+|x|+|y|)$ by Assumption~\ref{qt:smooth-factor}(2), Cauchy--Schwarz and \eqref{qt:sde-moment} yield
\[
 \mathbb E\|SS^\top(Y_r)-SS^\top(x)\|\le CA^{1/2}(1+|x|^2),
 \qquad
 \mathbb E[|Y_r-x||\beta_r(Y_r)|]\le C(1+\bar\gamma(r))A^{1/2}(1+|x|^2),
\]
and hence
\[
 \Bigl\|\mathbb E[(Y_t-x)(Y_t-x)^\top]-\int_u^t\bar q(r)\dd r\,SS^\top(x)\Bigr\|
 \le CA^{3/2}(1+|x|^2).
\]
Using \eqref{qt:sde-moment}, \eqref{qt:taylor} and $SS^\top=\frac v2I_d$, we obtain
\begin{equation}
 \begin{aligned}
 &\Bigl|P_{u,t}f(x)-f(x)+\int_u^t\beta_r(x)\dd r\cdot\nabla f(x)
   -\frac{v(x)}4\Delta f(x)\int_u^t\bar q(r)\dd r\Bigr|\\
 &\qquad\le C\|f\|_{3,\infty}A^{1+\delta/2}(1+|x|^2)^{p/2}.
 \end{aligned}
 \label{qt:sde-local}
\end{equation}

For $n\le j<k_n(T)$, define
\[
 \chi_j:=\int_{s_j}^{s_{j+1}}\bigl(|\gamma_j-\bar\gamma(r)|+|a_j/\gamma_j-\bar q(r)|\bigr)\dd r.
\]
Since $\nabla U_\gamma(x)=\mathbb E\nabla U(x+\sqrt\gamma Z)$ and the odd moments of $Z$ vanish, Taylor's formula gives $|\nabla U_\gamma(x)-\nabla U(x)|\le C\gamma$ under Assumption~\ref{qt:smooth-factor}(1), and $|\nabla U_\gamma(x)-\nabla U(x)-\frac\gamma2\nabla\Delta U(x)|\le C\gamma^2$ when the fifth derivatives of $U$ are bounded. When $\bar\gamma\equiv0$, we have $a_j\gamma_j=\int_{s_j}^{s_{j+1}}\gamma_j\dd r\le\chi_j$; when $\bar\gamma\not\equiv0$, $|\nabla\Delta U(x)|\le C(1+|x|)$ yields
\begin{align*}
 \Bigl|a_j\nabla U_{\gamma_j}(x)-\int_{s_j}^{s_{j+1}}\beta_r(x)\dd r\Bigr|
 &\le a_j\Bigl|\nabla U_{\gamma_j}(x)-\nabla U(x)-\frac{\gamma_j}2\nabla\Delta U(x)\Bigr|\\
 &\quad+\frac{|\nabla\Delta U(x)|}2\int_{s_j}^{s_{j+1}}|\gamma_j-\bar\gamma(r)|\dd r.
\end{align*}
Hence, in both cases,
\[
 \Bigl|a_j\nabla U_{\gamma_j}(x)-\int_{s_j}^{s_{j+1}}\beta_r(x)\dd r\Bigr|
 \le C(a_j\gamma_j^2+\chi_j)(1+|x|).
\]
Moreover, since $\int_{s_j}^{s_{j+1}}q_n(r)\dd r=a_j^2/\gamma_j$ and $\gamma_j\le1$,
\[
 A(s_j,s_{j+1})\le\ell_j+a_j\gamma_j+\chi_j\le2\ell_j+\chi_j,
 \qquad
 \Bigl|\int_{s_j}^{s_{j+1}}\bar q(r)\dd r-a_j^2/\gamma_j\Bigr|\le\chi_j.
\]
If $\chi_j\le1$, then $A(s_j,s_{j+1})\le3$ and $A(s_j,s_{j+1})^{1+\delta/2}\le C(\ell_j^{1+\delta/2}+\chi_j)$, so \eqref{qt:chain-local} and \eqref{qt:sde-local} yield
\begin{equation}
 |\E_x[f(x + \Delta_j)] - P_{s_j,s_{j+1}}f(x)|
 \le C\|f\|_{3,\infty}(1+|x|^2)^{p/2}
 \bigl(\ell_j^{1+\delta/2}+a_j\gamma_j^2+\chi_j\bigr).
 \label{qt:local-difference}
\end{equation}
If $\chi_j>1$, \eqref{qt:local-difference} follows directly from $|\E_x[f(x+\Delta_j)]|,|P_{s_j,s_{j+1}}f(x)|\le\|f\|_\infty$.

\paragraph{Telescoping and interpolation.}
Fix $k$ with $s_k\le T$. By the Chapman--Kolmogorov equation and conditioning on $\mathcal F_j$,
\[
 \mathbb Ef(X_k^{n,x})-P_{0,s_k}f(x)
 =\sum_{j=n}^{k-1}\mathbb E\bigl[P_{s_{j+1},s_k}f(X_{j+1}^{n,x})-P_{s_j,s_{j+1}}P_{s_{j+1},s_k}f(X_j^{n,x})\bigr].
\]
Since $T<s_{k_n(T)+1}\le B_n$, we have $A(s_{j+1},s_k)\le B_n+\int_0^T(\bar\gamma(r)+\bar q(r))\dd r$ and $\sum_{j=n}^{k-1}\chi_j\le \mathcal E$. Applying \eqref{qt:semigroup}, \eqref{qt:chain-moment} and \eqref{qt:local-difference}, we obtain
\begin{equation}
 \begin{aligned}
 |\mathbb Ef(X_k^{n,x})-P_{0,s_k}f(x)|
 &\le Ce^{C[B_n+\int_{0}^{T}(\bar\gamma(r)+\bar q(r))\dd r]}
     \|f\|_{3,\infty}(1+|x|^2)^{p/2}\\
 &\quad\times\Bigl[\sum_{j=n}^{k-1}
        (\ell_j^{1+\delta/2}+a_j\gamma_j^2)+\mathcal E\Bigr].
 \end{aligned}
 \label{qt:grid}
\end{equation}

For $t\in[0,T]$, set $k:=k_n(t)$ and $\vartheta:=(t-s_k)/a_k\in[0,1)$, so that $\widehat X^{n,x}(t)=X_k^{n,x}+\vartheta\Delta_k$. By Taylor's formula, \eqref{ti:moments} and \eqref{qt:chain-moment},
\begin{align*}
 \bigl|\mathbb E[f(X_k^{n,x}+\vartheta\Delta_k)-f(X_k^{n,x})]\bigr|
 &\le\|Df\|_\infty\mathbb E|\mathbb E[\Delta_k\mid\mathcal F_k]|
      +\tfrac12\|D^2f\|_\infty\mathbb E|\Delta_k|^2\\
 &\le Ce^{CB_n}\|f\|_{3,\infty}\ell_k(1+|x|^2)^{p/2}.
\end{align*}
By It\^o's formula, $|\mathcal L_rf(y)|\le C\|f\|_{3,\infty}(1+\bar\gamma(r)+\bar q(r))(1+|y|^2)$ and the SDE moment bound,
\[
 |P_{0,t}f(x)-P_{0,s_k}f(x)|
 \le Ce^{CA(0,T)}\|f\|_{3,\infty}(1+|x|^2)^{p/2}A(s_k,t),
\]
where $A(s_k,t)\le a_k+a_k\gamma_k+a_k^2/\gamma_k+\mathcal E\le2\ell_k+\mathcal E$. Combining these two bounds with \eqref{qt:grid} proves \eqref{ti:d3}.

\paragraph{Bounded-Lipschitz distance.}
Fix a smooth nonnegative compactly supported mollifier $\varphi$ with $\int\varphi=1$, set $\varphi_\epsilon(z):=\epsilon^{-d}\varphi(z/\epsilon)$ for $\epsilon\in(0,1]$, and define $f_\epsilon:=f*\varphi_\epsilon$ for $f$ with $\|f\|_\infty\le1$ and $\operatorname{Lip}(f)\le1$. Using $D^rf_\epsilon(x)=\int[f(x-z)-f(x)]D^r\varphi_\epsilon(z)\dd z$ ($r=1,2,3$), we obtain
\[
 \|f-f_\epsilon\|_\infty\le C\epsilon,
 \qquad \|f_\epsilon\|_{3,\infty}\le C\epsilon^{-2}.
\]
Applying \eqref{ti:d3} to $f_\epsilon$, we have
\begin{align*}
 \bigl|\mathbb Ef(\widehat X^{n,x}(t))-\mathbb Ef(Y_t^{n,x})\bigr|
 &\le 2\|f-f_\epsilon\|_\infty+\|f_\epsilon\|_{3,\infty}\,CR_n(T)(1+|x|^2)^{p/2}\\
 &\le C\epsilon+C\epsilon^{-2}R_n(T)(1+|x|^2)^{p/2}.
\end{align*}
Choosing $\epsilon:=[R_n(T)(1+|x|^2)^{p/2}]^{1/3}$ when $R_n(T)(1+|x|^2)^{p/2}\le1$, and using $d_{\rm BL}\le2$ otherwise, yields \eqref{ti:bl}.
\end{proof}

\subsection{Proof of Example~\ref{ti:polynomial}}\label{app:example}

\begin{proof}
Throughout this proof, $C_T$ denotes a generic constant depending only on $T$, $A$, $\alpha$, and on $q_1$, $q_0$ and $\operatorname{Lip}(q)$ in (i), or on $B$ and $\beta$ in (ii) and (iii), which may change from line to line. Let $n\le j\le k_n(T)$. In all three cases, $a_j/\gamma_j\le C_T$: it equals $q(t_j)\le q_1$ in (i), is at most $Bj^{\beta-\alpha}\le B$ in (ii), and is at most $(A/B)j^{\beta-\alpha}\le A/B$ in (iii). Since $a_j\le Aj^{-\alpha}\le An^{-\alpha}$ and $\sum_{j=n}^{k_n(T)}a_j\le T+1$, we have $a_j+a_j^2/\gamma_j\le C_Tn^{-\alpha}$, so the exponential factor in $R_n(T)$ is at most $C_T$ and
\begin{align*}
 \sum_{j=n}^{k_n(T)}\Bigl(a_j+\frac{a_j^2}{\gamma_j}\Bigr)^{1+\delta/2}
 &\le C_Tn^{-\alpha\delta/2},
 &\max_{n\le j\le k_n(T)}\Bigl(a_j+\frac{a_j^2}{\gamma_j}\Bigr)
 &\le C_Tn^{-\alpha},\\
 \sum_{j=n}^{k_n(T)}a_j\gamma_j^2
 &\le C_T\sup_{j\ge n}\gamma_j^2,
 &\int_0^T\gamma_{k_n(t)}\dd t
 &\le\sum_{j=n}^{k_n(T)}a_j\gamma_j\le C_T\sup_{j\ge n}\gamma_j.
\end{align*}

We now bound the two integrals in $R_n(T)$ in each case.
\begin{enumerate}[(i)]
 \item On $[s_j^{(n)},s_{j+1}^{(n)})$, $q_n(t)=q(t_j)$ and $0\le t_n+t-t_j\le a_j$, so
 \[
  \int_0^T|q_n(t)-\bar q_n(t)|\dd t
  \le \operatorname{Lip}(q)\,T\max_{n\le j\le k_n(T)}a_j\le C_Tn^{-\alpha}.
 \]
 Since $\gamma_j\le1$ and $\bar\gamma_n\equiv0$, combining with the bounds above yields $R_n(T)\le C_T(n^{-\alpha\delta/2}+\sup_{j\ge n}\gamma_j)$. If $q\ge q_0$, then $\gamma_j\le a_j/q_0\le C_Tn^{-\alpha}$, so $R_n(T)\le C_Tn^{-\alpha\delta/2}$.
 \item Since $\bar\gamma_n\equiv0$ and $\bar q_n\equiv0$, we have $\sup_{j\ge n}\gamma_j\le Bn^{-\beta}$ and
 \[
  \int_0^Tq_n(t)\dd t
  \le\sum_{j=n}^{k_n(T)}a_jBj^{\beta-\alpha}\le C_Tn^{-(\alpha-\beta)},
 \]
 giving $R_n(T)\le C_Tn^{-\min\{\alpha\delta/2,\,\beta,\,\alpha-\beta\}}$.
 \item Both integrals in $R_n(T)$ vanish and $\sup_{j\ge n}\gamma_j^2\le B^2n^{-2\beta}$, so $R_n(T)\le C_Tn^{-\min\{\alpha\delta/2,\,2\beta\}}$. \qedhere
\end{enumerate}
\end{proof}

\subsection{Proof of Corollary~\ref{ti:forward}}

\begin{proof}
The first two estimates follow from \eqref{ti:d3} and \eqref{ti:bl} with $x=\xi_n$ and from $d_3,d_{\rm BL}\le2$. Taking expectations in the second one yields, for every compact $K\subset\mathbb R^d$ and $t\in[0,T]$,
\[
 d_{\rm BL}\bigl(\Law(\widehat X^{n,\xi_n}(t)),\Law(Y_t^{n,\xi_n})\bigr)
 \le\sup_{x\in K}CR_n(T)^{1/3}(1+|x|^2)^{p/6}
       +2\mathbb P(\xi_n\notin K).
\]
Letting $n\to\infty$ and then letting $K$ increase, by tightness, gives the limit. Taking expectations in the first two estimates, we obtain the last two estimates (for the second, $p\le3$ ensures that $\mathbb E|\xi_n|^2<\infty$ implies $\mathbb E(1+|\xi_n|^2)^{p/6}<\infty$).
\end{proof}

\subsection{Proof of Theorem~\ref{ti:path}}

\begin{proof}
Fix $T<\infty$ and define, for $u>0$,
\[
 \Lambda_T(u):=\sup_{n\ge N_0}\sup_{\substack{A\subset[0,T+1]\ {\rm measurable}\\ |A|\le u}}\int_Aq_n(r)\dd r.
\]
Splitting $\int_Aq_n\dd r$ on $\{q_n\le M\}$ and $\{q_n>M\}$ in \eqref{ti:noise-ui} (applied on $[0,T+1]$), we have
\begin{equation}\label{ti:path-ui-conseq}
 \sup_{n\ge N_0}\int_0^{T+1}q_n(r)\dd r<\infty,\qquad
 \lim_{u\downarrow0}\Lambda_T(u)=0.
\end{equation}
Since $\lim_{n\to\infty}R_n(T+1)=0$ and $\int_0^{T+1}\gamma_{k_n(r)}\dd r\le(T+1)\sup_{j\ge n}\gamma_j$, the two integrals in $R_n(T+1)$ yield
\begin{equation}\label{ti:path-profile-errors}
 \lim_{n\to\infty}\int_0^{T+1}|\bar q_n(r)-q_n(r)|\dd r=0,\qquad
 \lim_{n\to\infty}\int_0^{T+1}\bar\gamma_n(r)\dd r=0.
\end{equation}
Together with \eqref{ti:path-ui-conseq}, \eqref{ti:path-profile-errors} implies that $(\bar q_n)_{n\ge N_0}$ and $(\bar\gamma_n)_{n\ge N_0}$ are uniformly integrable on $[0,T+1]$.

\paragraph{Moment bounds and tightness.}
Recall $\ell_j=a_j+a_j^2/\gamma_j$,  $B_n=\sum_{j=n}^{k_n(T)}\ell_j$ and $L_n:=\max_{n\le j\le k_n(T)}\ell_j$. For all large $n$, $h_n\le1$ and
\[
 B_n\le T+1+\int_0^{T+1}q_n(r)\dd r,\qquad
 L_n\le h_n+\Lambda_T(h_n),
\]
so $\sup_n B_n<\infty$, $\lim_{n\to\infty}L_n=0$ by \eqref{ti:path-ui-conseq}, and
\begin{equation}\label{ti:path-remainders}
 \sum_{j=n}^{k_n(T)}\ell_j^{1+\delta/2}\le B_n L_n^{\delta/2},
 \qquad
 \lim_{n\to\infty}\sum_{j=n}^{k_n(T)}\ell_j^{1+\delta/2}=0.
\end{equation}
Fix a compact $K\subset\mathbb R^d$. As in \eqref{qt:chain-moment} and the proof of Lemma~\ref{dif:moments-containment}, replacing $a_j$ by $\ell_j$ (via \eqref{ti:moments}) and stopping at $\tau_R^{n,x}:=\inf\{j\ge n:|X_j^{n,x}|\ge R\}$ gives, uniformly over large $n$ and $x\in K$,
\begin{equation}\label{ti:path-exit}
 \max_{n\le j\le k_n(T)+1}\mathbb E(1+|X_j^{n,x}|^2)^{p/2}\le C_{K,T},
 \qquad
 \mathbb P\!\left(\max_{n\le j\le k_n(T)+1}|X_j^{n,x}|\ge R\right)
 \le \frac{C_{K,T}}{1+R^2}.
\end{equation}
By It\^o's formula, the Burkholder--Davis--Gundy inequality and Gronwall's inequality with $(1+\bar\gamma_n(r)+\bar q_n(r))\dd r$, together with \eqref{ti:path-ui-conseq} and \eqref{ti:path-profile-errors}, \eqref{ti:path-exit} also holds with $X_j^{n,x}$, $n\le j\le k_n(T)+1$, replaced by $Y_t^{n,x}$, $0\le t\le T$.

Fix $R>0$, set $\tau_R:=\tau_R^{n,x}$ and $I_j:=\mathbf 1_{\{j<\tau_R\}}$, and decompose the stopped step process as
\[
 X_{k_n(t)\wedge\tau_R}^{n,x}=x+B_R^{(n)}(t)+M_R^{(n)}(t),
\]
where $B_R^{(n)}(t):=\sum_{j=n}^{k_n(t)-1}I_j\mathbb E[\Delta_j\mid\mathcal F_j]$ and $M_R^{(n)}$ is an $(\mathcal F_{k_n(t)})$-martingale. For any stopping time $\theta_n\le T$ and $u>0$, the step sizes $a_j$ with $s_j^{(n)}\in[\theta_n,(\theta_n+u)\wedge T]$ sum to at most $u+2h_n$, so \eqref{ti:moments} yields
\begin{align*}
 \bigl|B_R^{(n)}((\theta_n+u)\wedge T)-B_R^{(n)}(\theta_n)\bigr|
 &\le C_R(u+2h_n),\\
 \mathbb E\bigl[\bigl|M_R^{(n)}((\theta_n+u)\wedge T)-M_R^{(n)}(\theta_n)\bigr|^2\bigr]
 &\le C_R\bigl(u+2h_n+\Lambda_T(u+2h_n)\bigr).
\end{align*}
Moreover, for every $\epsilon>0$, \eqref{ti:moments} and a union bound give
\[
 \mathbb P\!\left(\max_{n\le j\le k_n(T)}I_j|\Delta_j|>\epsilon\right)
 \le C_R\epsilon^{-p}\sum_{j=n}^{k_n(T)}\ell_j^{1+\delta/2},
\]
which tends to zero by \eqref{ti:path-remainders}. By Aldous' criterion \citep{aldous1978stopping}, \eqref{ti:path-ui-conseq} and \eqref{ti:path-exit}, the processes $X_{k_n(\cdot)}^{n,x}$ are tight in $D([0,T];\mathbb R^d)$; since their maximal jump tends to zero in probability, they are C-tight \cite[Proposition~VI.3.26]{jacod2003limit} and since $\sup_{t\le T}|\widehat X^{n,x}(t)-X_{k_n(t)}^{n,x}|\le\max_{n\le j\le k_n(T)}|\Delta_j|$, so are the affine interpolations $\widehat X^{n,x}$. For $Y^{n,x}$, before exit from the ball of radius $R$, the drift variation and martingale quadratic variation on any interval $I\subset[0,T]$ are bounded by $C_R\int_I(1+\bar\gamma_n(r))\dd r$ and $C_R\int_I\bar q_n(r)\dd r$, respectively, so uniform integrability implies tightness of $(Y^{n,x})$ in $C([0,T];\mathbb R^d)$.

\paragraph{Identification of common subsequential limits.}
Take any subsequence and $x_n\to x$. By \eqref{ti:path-ui-conseq}, $\int_0^t q_n(r)\dd r, t\in[0,T],$ are uniformly bounded and equicontinuous; along a further subsequence, they converge uniformly on $ [0,T]$ to a function that is absolutely continuous by \eqref{ti:path-ui-conseq}, hence equal to $\int_0^t q(r)\dd r$ for some integrable $q\ge0$. By \eqref{ti:path-profile-errors}, both $q_n(r)\dd r$ and $\bar q_n(r)\dd r$ converge weakly to $q(r)\dd r$ on $[0,T]$.

Fix $f\in C_c^\infty(\mathbb R^d)$. By \eqref{dif:bias}, \eqref{qt:chain-local}, \eqref{ti:path-remainders} and \eqref{ti:path-exit}, the discrete martingale $f(X_{k_n(t)}^{n,x_n})-f(x_n)-\sum_{j=n}^{k_n(t)-1}\mathbb E[f(X_{j+1}^{n,x_n})-f(X_j^{n,x_n})\mid\mathcal F_j]$ differs in $L^1$ by at most
\[
 C_{f,K,T}\Bigl(\sup_{j\ge n}\gamma_j^{1/2}+L_n+\sum_{j=n}^{k_n(T)}\ell_j^{1+\delta/2}\Bigr)
\]
(which vanishes as $n\to\infty$) from
\begin{equation}\label{ti:path-generator-form}
 f(X_{k_n(t)}^{n,x_n})-f(x_n)
 -\int_0^t\Bigl\{-\nabla U(X_{k_n(r)}^{n,x_n})\cdot\nabla f(X_{k_n(r)}^{n,x_n})
   +\frac{q_n(r)v(X_{k_n(r)}^{n,x_n})}{4}\Delta f(X_{k_n(r)}^{n,x_n})\Bigr\}\dd r.
\end{equation}
Note that if continuous paths $z_n\to z$ uniformly on $[0,T]$ and $g\in C_b(\mathbb R^d)$, then
\begin{align*}
 \Bigl|\int_0^t g(z_n(r))q_n(r)\dd r-\int_0^t g(z(r))q(r)\dd r\Bigr|
 &\le \sup_{r\le T}|g(z_n(r))-g(z(r))|\int_0^T q_n(r)\dd r\\
 &\quad+\Bigl|\int_0^t g(z(r))(q_n(r)-q(r))\dd r\Bigr|,
\end{align*}
which tends to zero by \eqref{ti:path-ui-conseq} and weak convergence of $q_n(r)\dd r$ to $q(r)\dd r$. Since $\sup_{t\le T}|\widehat X^{n,x_n}(t)-X_{k_n(t)}^{n,x_n}|\le\max_{n\le j\le k_n(T)}|\Delta_j|\to0$ in probability, and the integrands in \eqref{ti:path-generator-form} are bounded by $C_f(1+q_n(r))$ with $\sup_n\int_0^Tq_n(r)\dd r<\infty$ by \eqref{ti:path-ui-conseq}, \cite[Chapter~4, Theorem~8.10]{ethier1986markov}, combined with this estimate, shows that every subsequential limit $Z$ of $(\widehat X^{n,x_n})$ solves the martingale problem for
\[
 \mathcal L_tf:=-\nabla U\cdot\nabla f+\frac{q(t)v}{4}\Delta f.
\]
By It\^o's formula, \eqref{ti:path-profile-errors} and the same limit measure for $\bar q_n(r)\dd r$, every subsequential limit of $(Y^{n,x_n})$ solves the same martingale problem.

The coefficients of $\dd Z_t=-\nabla U(Z_t)\dd t+\sqrt{q(t)v(Z_t)/2}\dd W_t$ have linear growth, and the squares of their Lipschitz constants in $x$ are bounded by $C(1+q(t))\in L^1([0,T])$. By Picard iteration and Gronwall's inequality, pathwise uniqueness holds, and hence the martingale problem has a unique solution. Therefore all subsequential limits of $(\widehat X^{n,x_n})$ and $(Y^{n,x_n})$ have the same law.

We now prove \eqref{ti:path-comparison}. Suppose that it fails for a compact $K$. Then there exist $x_n\in K$ with $x_n\to x$ and a subsequence along which the distance in \eqref{ti:path-comparison} is bounded away from zero. This contradicts the fact that both sequences have the same subsequential limits.

For the random initial values $\xi_n$, conditioning on $\xi_n$ and using $d_{\mathrm{BL},T}\le2$ yield, for every compact $K$,
\[
 \begin{aligned}
 &d_{\mathrm{BL},T}\bigl(\Law(\widehat X^{n,\xi_n}|_{[0,T]}),\Law(Y^{n,\xi_n}|_{[0,T]})\bigr)\\
 &\qquad\le\sup_{x\in K}d_{\mathrm{BL},T}\bigl(\Law(\widehat X^{n,x}|_{[0,T]}),\Law(Y^{n,x}|_{[0,T]})\bigr)
 +2\,\mathbb P(\xi_n\notin K).
 \end{aligned}
\]
Letting $n\to\infty$ and then letting $K$ increase, by tightness, proves the second assertion.
\end{proof}

\subsection{Proof of Theorem~\ref{long:general}}\label{sec:proof3.6}

\begin{proof}
Since $t_j+T_j\ge t_j$ and $\lim_{j\to\infty}t_j=\infty$, for all large $N$ the index $m:=\max\{j\ge1:t_j+T_j\le t_N\}$ satisfies $1\le m\le N$ and $\lim_{N\to\infty}m=\infty$. By maximality of $m$, $t_m+T_m\le t_N<t_{m+1}+T_{m+1}$, so for all sufficiently large $N$,
\[
 T_m\le s_N^{(m)}=t_N-t_m<T_m+a_m+|T_{m+1}-T_m|\le T_m+1.
\]
By Assumption~\ref{dif:assumptions}(4), $\Law(X_N\mid\mathcal F_m)=\Law(\widehat X^{m,x}(s_N^{(m)}))|_{x=X_m}$. For any $f$ with $\|f\|_\infty\le1$ and $\operatorname{Lip}(f)\le1$,
\begin{align*}
 |\mathbb Ef(X_N)-\pi f|
 &\le \mathbb E\bigl[\mathbf 1_{\{X_m\in K\}}\bigl|\mathbb E[f(X_N)\mid\mathcal F_m]-\pi f\bigr|\bigr]
      +2\,\mathbb P(X_m\notin K)\\
 &\le e_m(T_m+1,K)+A_m(T_m,K)+2\,\mathbb P(X_m\notin K),
\end{align*}
where the second inequality uses the triangle inequality with $\mathbb Ef(Y_{s_N^{(m)}}^{m,X_m})$ and $s_N^{(m)}\in[T_m,T_m+1]$. Taking the supremum over $f$ yields \eqref{long:three-errors}.

Fix $\varepsilon>0$. By tightness, choose a compact $K\subset\mathbb R^d$ with $\sup_j\mathbb P(X_j\notin K)\le\varepsilon$. In case~(i), applying \eqref{long:three-errors} with $T_n:=T$ and using \eqref{long:local-approx}, we have
\[
 \limsup_{N\to\infty}d_{\rm BL}(\Law(X_N),\pi)
 \le\limsup_{n\to\infty}A_n(T,K)+2\varepsilon;
\]
letting $T\to\infty$ by \eqref{long:general-attraction} yields $\limsup_{N\to\infty}d_{\rm BL}(\Law(X_N),\pi)\le2\varepsilon$. In case~(ii), passing to the limit in \eqref{long:three-errors} via \eqref{long:growing} gives the same bound. Letting $\varepsilon\downarrow0$ concludes the proof.
\end{proof}

\section{Proofs for Section~\ref{sec:optimization}}\label{app:section5}

\subsection{Proofs of Proposition~\ref{long:design} and Corollary~\ref{sc:corollary}}

\begin{proof}[Proof of Proposition~\ref{long:design}]
Since $\bar q$ is bounded, $a_j=\bar q(t_j)\gamma_j\le (\sup \bar q)\gamma_j$. The sequence $(t_j)$ is nondecreasing; if $\lim_{j\to\infty}t_j=t_\infty<\infty$, then $\lim_{j\to\infty}a_j=\bar q(t_\infty)\bar\gamma(t_\infty)>0$ by continuity, contradicting $\sum_j a_j<\infty$. Hence $\sum_j a_j=\infty$, $\lim_{j\to\infty}\gamma_j=\lim_{j\to\infty}\bar\gamma(t_j)=0$, and $\lim_{j\to\infty}a_j=0$, proving Assumption~\ref{ass:schedule}.

Fix $T\ge0$, and let $C$ denote a generic constant depending only on $\sup \bar q$ and $T$. For $n\le j\le k_n(T)$, we have $a_j+a_j^2/\gamma_j\le(1+\sup \bar q)a_j$ and $\sum_{j=n}^{k_n(T)}a_j\le T+h_n$, so the exponential factor in $R_n(T)$ is bounded by $C$ and
\[
 \sum_{j=n}^{k_n(T)}\Bigl(a_j+\frac{a_j^2}{\gamma_j}\Bigr)^{1+\delta/2}\le Ch_n^{\delta/2},
 \qquad
 \max_{n\le j\le k_n(T)}\Bigl(a_j+\frac{a_j^2}{\gamma_j}\Bigr)\le Ch_n,
 \qquad
 \sum_{j=n}^{k_n(T)}a_j\gamma_j^2\le C\sup_{j\ge n}\gamma_j^2.
\]
On $[s_j^{(n)},s_{j+1}^{(n)})$, $q_n(t)=\bar q(t_j)$, $\gamma_{k_n(t)}=\bar\gamma(t_j)$ and $|t_n+t-t_j|\le h_n$. Writing $\omega_g(h):=\sup_{|u-v|\le h}|g(u)-g(v)|$, we obtain
\[
 \int_0^T|q_n(t)-\bar q_n(t)|\dd t\le T\omega_{\bar q}(h_n),
 \qquad
 \int_0^T|\gamma_{k_n(t)}-\bar\gamma(t_n+t)|\dd t\le T\omega_{\bar\gamma}(h_n),
\]
and $\int_0^T\gamma_{k_n(t)}\dd t\le(T+1)\sup_{j\ge n}\gamma_j$ when $\bar\gamma_n\equiv0$. By uniform continuity of $\bar q,\bar\gamma$ and $\lim_{n\to\infty}h_n=\lim_{n\to\infty}\sup_{j\ge n}\gamma_j=0$, we obtain $\lim_{n\to\infty}R_n(T)=0$ in both cases, proving~(i). By Theorem~\ref{ti:theorem}, this implies \eqref{long:local-approx}, and Theorem~\ref{long:general}(i) yields~(ii).
\end{proof}

\begin{proof}[Proof of Corollary~\ref{sc:corollary}]
By \eqref{sc:clock}, $a_j\le1/j$ and $\sum_ja_j=\infty$, with $a_j,\gamma_j\in(0,1]$ for all $j\ge1$. We apply Example~\ref{ti:polynomial} with $A=1$ and $\alpha=1$:
\begin{itemize}
 \item In case~\ref{sc:case-gradient}, $\lambda=1$ and $e^{t_j}\ge j$ by \eqref{sc:clock}, so $\gamma_j=e^{-rt_j}\le j^{-r}$ and $a_j/\gamma_j=e^{-(1-r)t_j}\le j^{r-1}$; Example~\ref{ti:polynomial}(ii) with $B=1$ and $\beta=r$ yields $R_n(T)\le C_Tn^{-\min\{r,\,1-r,\,\delta/2\}}$.
 \item In case~\ref{sc:case-langevin}, $\gamma_j=\kappa a_j$; Example~\ref{ti:polynomial}(i) with $q\equiv1/\kappa$ gives $R_n(T)\le C_Tn^{-\delta/2}$.
 \item In case~\ref{sc:case-annealing}, $\lambda=1$, $\bar q(t)=1/(b\log(e+t))\in(0,1/b]$ has Lipschitz constant $1/(be)$, and \eqref{sc:clock} implies $e^{-t_j}\le1/j$ and $t_j\le\log(2j)$. Hence
 \[
  \sup_{j\ge n}\gamma_j
  =\sup_{j\ge n}\frac{a_j}{\bar q(t_j)}
  \le\sup_{j\ge n}\frac{b\log(e+\log(2j))}{j}
  =\frac{b\log(e+\log(2n))}{n}\le C n^{-\delta/2},
 \]
 so Example~\ref{ti:polynomial}(i) yields $R_n(T)\le C_Tn^{-\delta/2}$.
\end{itemize}
The final claim follows from \eqref{ti:d3} and \eqref{ti:bl}.
\end{proof}

\subsection{Proof of Corollary~\ref{sc:annealing-limit}}

\begin{proof}
Throughout this proof, $C$ denotes a generic constant independent of $n$ and $T$, which may change from line to line. Replacing $U$ by $U-\min U$ leaves \eqref{dif:recursion}, \eqref{ti:sde} and $\pi$ unchanged, so we assume $\min U=0$. We verify the hypotheses of Theorem~\ref{long:general}(ii) with $\bar\gamma_n:=0$ and $\bar q_n(t):=\bar q(t_n+t)$; Assumption~\ref{ass:schedule} holds by Proposition~\ref{long:design}.

\emph{(a) Tightness.}
Since $v\equiv v_0$ and $a_n/\gamma_n=\bar q(t_n)\le1/b$, the noise term $\Xi_n$ in the proof of Proposition~\ref{fwd:stability}(i) satisfies $\mathbb E[|\Xi_n|^2\mid\mathcal F_n]\le a_ndv_0/(2b)$. That proof then gives \eqref{fwd:second-moment-recursion} with $D_n$ replaced by $2m$, whence $\sup_n\mathbb E|X_n|^2<\infty$ and $(\Law(X_n))$ is tight.

\emph{(b) Choice of $T_n$.}
For $s>1$, define $\beta(s)>s$ by $\int_s^{\beta(s)}\frac{\log s}{\log u}\dd u=s^{2/3}$. By \citep[p.~1003]{gelfand1991recursive}, there exists $s_0\ge e$ such that $s+s^{2/3}\le\beta(s)\le s+2s^{2/3}$ for $s\ge s_0$. Differentiating the defining relation yields
\[
 \beta'(s)=\frac{\log\beta(s)}{\log s}\left(1+\frac23s^{-1/3}
 -\frac1s\int_s^{\beta(s)}\frac{\dd u}{\log u}\right),
\]
so $\lim_{s\to\infty}\beta'(s)=1$; enlarging $s_0$, we assume $\beta'\ge1/2$ on $[s_0,\infty)$. Set $s_n:=e+t_n$, and define $T_n:=\beta(s_n)-s_n$ if $s_n\ge s_0$ and $T_n:=0$ otherwise. Since $s_{n+1}-s_n=a_n\to0$ and $\lim_{s\to\infty}\beta'(s)=1$, the mean value theorem implies $\lim_{n\to\infty}|T_{n+1}-T_n|=0$. Moreover, $e^{t_n}\le2n$ by \eqref{sc:clock}, so
\begin{equation}\label{sc:horizon-bound}
 T_n\le2s_n^{2/3}\le2\bigl(e+\log(2n)\bigr)^{2/3}.
\end{equation}

\emph{(c) The first limit in \eqref{long:growing}.}
Using $\sup\bar q\le1/b$ and $\operatorname{Lip}(\bar q)\le1/(be)$ in the estimates of the proof of Proposition~\ref{long:design}, together with $h_n\le1/n$ (by \eqref{sc:clock}) and $\sup_{j\ge n}\gamma_j\le Cn^{-\delta/2}$ (from the proof of Corollary~\ref{sc:corollary}), we obtain
\[
 R_n(T)\le C(T+1)e^{CT}(h_n^{\delta/2}+\sup_{j\ge n}\gamma_j)\le C(T+1)e^{CT}n^{-\delta/2},
 \qquad n\ge1,\ T\ge0.
\]
For any compact $K\subset\mathbb R^d$, \eqref{ti:bl} and \eqref{sc:horizon-bound} yield
\[
 e_n(T_n+1,K)\le C_K\bigl((T_n+2)e^{C(T_n+1)}n^{-\delta/2}\bigr)^{1/3}\longrightarrow0
 \qquad\text{as }n\to\infty.
\]

\emph{(d) The second limit in \eqref{long:growing}.}
For $r>0$ and $|\theta|=1$, dissipativity gives $\langle\nabla U(r\theta),\theta\rangle\ge mr-M/r$, so $\lim_{|x|\to\infty}|\nabla U(x)|=\lim_{|x|\to\infty}U(x)=\infty$; by Assumption~\ref{qt:smooth-factor}(1), $\Delta U$ is bounded. Thus conditions (A1)--(A2) of \citep[p.~1001]{gelfand1991recursive} hold.

Define $c(u)^2:=v_0/(2b\log u)$ for $u\ge e$ and $c(u)^2:=v_0/(2b)$ for $u<e$, and let $\widetilde Y$ solve $\dd\widetilde Y_u=-\nabla U(\widetilde Y_u)\dd u+c(u)\dd W_u$. Denote by $\mathbb E_{s,x}$ and $\Law_{s,x}(\widetilde Y_u)$ the expectation and law when $\widetilde Y_s=x$. By Lipschitz continuity of $\nabla U$, boundedness of $c$, It\^o's formula and Gronwall's inequality,
\[
 \sup_{0\le r\le2}\mathbb E_{s,x}|\widetilde Y_{s+r}|^2\le C(1+|x|^2),
 \qquad s\ge0,\ x\in\mathbb R^d.
\]
Since $\bar q_n(t)=1/(b\log(e+t_n+t))$, the diffusion coefficient of \eqref{ti:sde} is $c(s_n+t)$, whence
\begin{equation}\label{sc:annealing-shift}
 \Law(Y_t^{n,x})=\Law_{s_n,x}(\widetilde Y_{s_n+t}),\qquad t\ge0.
\end{equation}
Because $v_0/(2b)>C_0$, \citep[Lemma~1]{gelfand1991recursive} (proved in \citep{chiang1987diffusions}) and the weak convergence of the measures with densities proportional to $\exp(-2U/\varepsilon^2)$ to $\pi$ yield $\lim_{s\to\infty}\sup_{x\in K}|\mathbb E_{s,x}f(\widetilde Y_{\beta(s)})-\pi(f)|=0$ for every $f\in C_b(\mathbb R^d)$ and compact $K$. Since $d_{\rm BL}$ metrizes weak convergence, it follows by contradiction along a subsequence $(s_k,x_k)$ that
\begin{equation}\label{sc:annealing-window}
 \lim_{s\to\infty}\sup_{x\in K}
 d_{\rm BL}\bigl(\Law_{s,x}(\widetilde Y_{\beta(s)}),\pi\bigr)=0
 \qquad\text{for every compact }K.
\end{equation}
Fix a compact $K$ and $t\in[T_n,T_n+1]$, so that $s_n+t\in[\beta(s_n),\beta(s_n)+1]$. Since $\beta'\ge1/2$, there exists $s'\in[s_n,s_n+2]$ with $\beta(s')=s_n+t$. By \eqref{sc:annealing-shift}, the Markov property, convexity of $d_{\rm BL}(\cdot,\pi)\le2$ and Markov's inequality, for every $R>0$ and $x\in K$,
\[
 d_{\rm BL}\bigl(\Law(Y_t^{n,x}),\pi\bigr)
 \le\sup_{s\ge s_n}\sup_{|y|\le R}
    d_{\rm BL}\bigl(\Law_{s,y}(\widetilde Y_{\beta(s)}),\pi\bigr)
   +\frac{2C(1+\sup_{z\in K}|z|^2)}{R^2}.
\]
Letting $n\to\infty$ via \eqref{sc:annealing-window} and then $R\to\infty$, we obtain $\lim_{n\to\infty}A_n(T_n,K)=0$.

By steps (a)--(d), Theorem~\ref{long:general}(ii) yields $\Law(X_n)\wto\pi$. By (A1)--(A2), $\pi$ is supported on $\argmin U$ \citep[p.~1002]{gelfand1991recursive}. Since $\argmin U$ is closed, the Portmanteau theorem gives, for every $r>0$,
\[
 \limsup_{n\to\infty}\mathbb P(\dist(X_n,\argmin U)\ge r)
 \le\pi(\{x:\dist(x,\argmin U)\ge r\})=0. \qedhere
\]
\end{proof}

\subsection{Proof of Theorem~\ref{dif:theorem}}

\begin{lemma}\label{dif:tightness}
Suppose that Assumption~\ref{dif:assumptions} and \eqref{dif:schedule} hold. For every $T<\infty$ and every
convergent sequence $(x_n)$, the laws of $\widehat X^{n,x_n}$ are tight
in $C([0,T];\mathbb R^d)$.
\end{lemma}

\begin{proof}
Fix a compact $K$ containing $(x_n)$, and set $\tau_R:=\tau_R^{n,x_n}$, $I_j:=\mathbf 1_{\{j<\tau_R\}}$ and $\Delta_j:=X_{j+1}^{n,x_n}-X_j^{n,x_n}$. By \eqref{dif:increment-moments} and $\sum_{j=n}^{k_n(T)}a_j\le T+h_n$, for every $\varepsilon>0$,
\[
 \sum_{j=n}^{k_n(T)}I_j\mathbb E\bigl[|\Delta_j|^2\mathbf 1_{\{|\Delta_j|>\varepsilon\}}\mid\mathcal F_j\bigr]
 \le C_R\varepsilon^{-\delta}\sum_{j=n}^{k_n(T)}a_j^{1+\delta/2}
 \le C_{R,T}\varepsilon^{-\delta}h_n^{\delta/2},
\]
and a union bound yields
\begin{equation}\label{dif:max-jump}
 \mathbb P\left(\max_{n\le j\le k_n(T)}I_j|\Delta_j|>\varepsilon\right)
 \le C_{R,T}\varepsilon^{-p}h_n^{\delta/2}.
\end{equation}
Both right-hand sides vanish since $\lim_{n\to\infty}h_n=0$.

Decompose the stopped step process as $X_{k_n(t)\wedge\tau_R}^{n,x_n}=x_n+B_R^{(n)}(t)+M_R^{(n)}(t)$, where $B_R^{(n)}(t):=\sum_{j=n}^{k_n(t)-1}I_j\mathbb E[\Delta_j\mid\mathcal F_j]$ and $M_R^{(n)}$ is an $(\mathcal F_{k_n(t)})$-martingale. For any stopping times $\theta_n\le T$ and deterministic $r_n\downarrow0$, the step sizes $ a_j$ between $\theta_n$ and $(\theta_n+r_n)\wedge T$ sum to at most $r_n+2h_n$, so by \eqref{dif:increment-moments}, we have
\[
 \bigl|B_R^{(n)}((\theta_n+r_n)\wedge T)-B_R^{(n)}(\theta_n)\bigr|
 +\mathbb E\bigl[\bigl|M_R^{(n)}((\theta_n+r_n)\wedge T)-M_R^{(n)}(\theta_n)\bigr|^2\bigr]
 \le C_R(r_n+2h_n).
\]
By Aldous' criterion, \eqref{dif:max-jump} and \eqref{dif:exit-bound} (letting $R\to\infty$), the processes $X_{k_n(\cdot)}^{n,x_n}$ are C-tight. Finally,
\[
 \sup_{t\le T}|\widehat X^{n,x_n}(t)-X_{k_n(t)}^{n,x_n}|
 \le\max_{n\le j\le k_n(T)}|\Delta_j|,
\]
which tends to zero in probability by \eqref{dif:exit-bound} and \eqref{dif:max-jump}, proving tightness of $(\widehat X^{n,x_n})$.
\end{proof}

Define the generator of \eqref{dif:sde} by
\begin{equation}\label{dif:generator}
 \mathcal Af(x):=-\nabla U(x)\cdot\nabla f(x)
       +\frac{v(x)}{4\kappa}\Delta f(x),
 \qquad f\in C_c^\infty(\mathbb R^d),
\end{equation}
and $\mathcal A_jf(x):=a_j^{-1}\mathbb E_x[f(x+\Delta_j)-f(x)]$.

\begin{lemma}\label{dif:generator-convergence}
Suppose that Assumption~\ref{dif:assumptions} and \eqref{dif:schedule} hold. For each
$f\in C_c^\infty(\mathbb R^d)$, there exist $C_f\ge0$ and a
deterministic sequence $(\epsilon_j(f))$ with
$\lim_{j\to\infty}\epsilon_j(f)=0$ such that
\begin{equation}\label{dif:generator-error}
 |\mathcal A_jf(x)-\mathcal Af(x)|\le\epsilon_j(f)
 +C_fa_j^{\delta/2}(1+|x|^2)^{p/2}.
\end{equation}
Consequently, for every compact $K$ and $T<\infty$,
\begin{equation}\label{dif:integrated-generator-error}
 \lim_{n\to\infty}\sup_{x\in K}\mathbb E
 \sum_{j=n}^{k_n(T)}a_j
 |\mathcal A_jf(X_j^{n,x})-\mathcal Af(X_j^{n,x})|=0.
\end{equation}
\end{lemma}

\begin{proof}
By Taylor's formula with remainder bounded by $C_f|u|^{2+\delta}$, together with \eqref{dif:mean}, \eqref{dif:raw-second} and \eqref{dif:increment-moments},
\[
 \mathcal A_jf(x)=-\nabla U_{\gamma_j}(x)\cdot\nabla f(x)
 +\frac12\left\{a_j\mathbb E_Z[G_{\gamma_j}(x,Z)G_{\gamma_j}(x,Z)^\top]
 +\frac{a_j}{4\gamma_j}\Gamma_{\gamma_j}(x)\right\}:D^2f(x)+r_j(x),
\]
where $|r_j(x)|\le C_fa_j^{\delta/2}(1+|x|^p)$. Since $\nabla f$ and $D^2f$ are compactly supported, \eqref{dif:bias}, \eqref{dif:estimator-moments}, \eqref{dif:covariance-limit} and $\lim_{j\to\infty}a_j/\gamma_j=1/\kappa$ yield \eqref{dif:generator-error}. Applying \eqref{dif:generator-error} and \eqref{dif:window-moment} with $\sum_{j=n}^{k_n(T)}a_j\le T+h_n$, we obtain
\[
 \sup_{x\in K}\mathbb E\sum_{j=n}^{k_n(T)}a_j|\mathcal A_jf(X_j^{n,x})-\mathcal Af(X_j^{n,x})|
 \le C_{K,T}(T+h_n)\Bigl(\sup_{j\ge n}\epsilon_j(f)+h_n^{\delta/2}\Bigr)\longrightarrow0
 \qquad\text{as }n\to\infty,
\]
proving \eqref{dif:integrated-generator-error}.
\end{proof}

\begin{proof}[Proof of Theorem~\ref{dif:theorem}]
By Assumption~\ref{dif:assumptions}, the coefficients of \eqref{dif:sde} are globally Lipschitz, so the martingale problem for \eqref{dif:generator} is well posed. By Lemma~\ref{dif:tightness}, every subsequence admits a further subsequence along which $\widehat X^{n,x_n}\wto Y$ in $C([0,T];\mathbb R^d)$ for a continuous process $Y$ with $Y_0=x$.

For $f\in C_c^\infty(\mathbb R^d)$, the process $M_\ell^{(n)}:=f(X_\ell^{n,x_n})-f(x_n)-\sum_{j=n}^{\ell-1}a_j\mathcal A_jf(X_j^{n,x_n})$ ($\ell\ge n$) is an $(\mathcal F_\ell)$-martingale. By \eqref{dif:integrated-generator-error} and $|\int_{s_{k_n(t)}^{(n)}}^t\mathcal Af(X_{k_n(u)}^{n,x_n})\dd u|\le h_n\|\mathcal Af\|_\infty$,
\[
 \lim_{n\to\infty}\mathbb E\Bigl|M_{k_n(t)}^{(n)}-\Bigl(f(X_{k_n(t)}^{n,x_n})-f(x_n)-\int_0^t\mathcal Af(X_{k_n(u)}^{n,x_n})\dd u\Bigr)\Bigr|=0,
 \qquad t\in[0,T].
\]
For any $0\le r_1<\cdots<r_k\le s<t\le T$ and bounded continuous $H:(\mathbb R^d)^k\to\mathbb R$, multiplying $M_{k_n(t)}^{(n)}-M_{k_n(s)}^{(n)}$ by $H(X_{k_n(r_1)}^{n,x_n},\ldots,X_{k_n(r_k)}^{n,x_n})\in\mathcal F_{k_n(s)}$ and passing to the limit using the boundedness of $f$, $\mathcal Af$ and $H$, we have
\[
 \mathbb E\left[\left\{f(Y_t)-f(Y_s)-\int_s^t\mathcal Af(Y_u)\dd u\right\}
 H(Y_{r_1},\ldots,Y_{r_k})\right]=0.
\]
Hence $Y$ solves the martingale problem for $\mathcal A$, so $\Law(Y)=\Law(Y^x)$, and the full sequence converges.
\end{proof}

\subsection{Proof of Corollary~\ref{dif:uniform-corollary}}

\begin{proof}
By Assumption~\ref{dif:assumptions}, the coefficients of \eqref{dif:sde} are globally Lipschitz, so coupling two solutions with the same Brownian motion and applying Gronwall's inequality yields
\begin{equation}\label{dif:lipschitz-flow}
 \mathbb E\sup_{0\le t\le T}|Y_t^x-Y_t^y|^2\le C_T|x-y|^2.
\end{equation}
In particular, $x\mapsto\Law(Y^x)$ is weakly continuous on $C([0,T];\mathbb R^d)$.

If \eqref{dif:uniform-path} failed, there would exist a subsequence and $x_n\in K$ with $\lim_{n\to\infty}x_n=x$ along which $|\mathbb EF(\widehat X^{n,x_n})-\mathbb EF(Y^{x_n})|$ stays bounded away from zero, contradicting $\lim_{n\to\infty}\mathbb EF(\widehat X^{n,x_n})=\lim_{n\to\infty}\mathbb EF(Y^{x_n})=\mathbb EF(Y^x)$ (by Theorem~\ref{dif:theorem} and weak continuity). Similarly, if \eqref{dif:uniform-semigroup} failed, extracting $x_n\to x$ and $u_n\to u$ in $[0,T]$ gives $\widehat X^{n,x_n}(u_n)\wto Y_u^x$ (by Theorem~\ref{dif:theorem}) and $Y_{u_n}^{x_n}\wto Y_u^x$ (by \eqref{dif:lipschitz-flow} and path continuity of $Y^x$), a contradiction.
\end{proof}

\subsection{Proof of Corollary~\ref{fwd:theorem}}

Define the path kernels
\[
 Q_{n,T}(x,\cdot):=\Law(\widehat X^{n,x}|_{[0,T]}),\qquad
 Q_T(x,\cdot):=\Law(Y^x|_{[0,T]}),
\]
and, for a probability measure $\nu$ on $\mathbb R^d$, $\nu Q_T:=\int Q_T(x,\cdot)\,\nu(\dd x)$, and similarly for $Q_{n,T}$.

\begin{lemma}\label{fwd:compact-kernel}
Suppose that Assumption~\ref{dif:assumptions} and \eqref{dif:schedule} hold. For every compact
$K\subset\mathbb R^d$,
\begin{equation}\label{fwd:compact-bl}
 \lim_{n\to\infty}\sup_{x\in K}
 d_{\mathrm{BL},T}\bigl(Q_{n,T}(x,\cdot),Q_T(x,\cdot)\bigr)=0.
\end{equation}
Moreover,
\begin{equation}\label{fwd:conditional-kernel}
 \Law(\widehat X(t_n+\cdot)|_{[0,T]}\mid\mathcal F_n)
 =Q_{n,T}(X_n,\cdot)\qquad\text{almost surely}.
\end{equation}
\end{lemma}

\begin{proof}
Since $d_{\mathrm{BL},T}$ metrizes weak convergence on $C([0,T];\mathbb R^d)$, \eqref{fwd:compact-bl} follows from Theorem~\ref{dif:theorem} and the weak continuity of $x\mapsto Q_T(x,\cdot)$ (by \eqref{dif:lipschitz-flow}) via the contradiction argument used for \eqref{dif:uniform-path}. By Assumption~\ref{dif:assumptions}(4), the conditional law of $(X_n,\ldots,X_{k_n(T)+1})$ given $\mathcal F_n$ is the product of the measurable one-step transition kernels started at $X_n$; since affine interpolation is measurable, \eqref{fwd:conditional-kernel} follows.
\end{proof}

\begin{proof}[Proof of Corollary~\ref{fwd:theorem}]
Define $e_{n,T}(x):=d_{\mathrm{BL},T}(Q_{n,T}(x,\cdot),Q_T(x,\cdot))$. Since $W^{(n)}$ is independent of $\mathcal F_n$, $\Law(Y^{(n)}|_{[0,T]}\mid\mathcal F_n)=Q_T(X_n,\cdot)$, and by \eqref{fwd:conditional-kernel}, $\Law(\widehat X(t_n+\cdot)|_{[0,T]})=\Law(X_n)Q_{n,T}$ and $\Law(Y^{(n)}|_{[0,T]})=\Law(X_n)Q_T$. Hence
\begin{equation}\label{fwd:mixture-distance}
 d_{\mathrm{BL},T}\bigl(\Law(X_n)Q_{n,T},\Law(X_n)Q_T\bigr)
 \le\mathbb E\,e_{n,T}(X_n).
\end{equation}
For $\varepsilon>0$, tightness yields a compact $K\subset\mathbb R^d$ with $\sup_n\mathbb P(X_n\notin K)\le\varepsilon$. Using $e_{n,T}\le2$,
\[
 \mathbb E\,e_{n,T}(X_n)\le\sup_{x\in K}e_{n,T}(x)+2\varepsilon.
\]
Letting $n\to\infty$ via \eqref{fwd:compact-bl} and then $\varepsilon\downarrow0$ proves \eqref{fwd:unconditional-approximation}.

If $\Law(X_n)\wto\nu$, then for every $f\in C_b(C([0,T];\mathbb R^d))$, the map $Q_Tf(x):=\int f(\omega)Q_T(x,\dd\omega)$ is bounded and continuous by \eqref{dif:lipschitz-flow}, so $\lim_{n\to\infty}\mathbb E[Q_Tf(X_n)]=\int Q_Tf\dd\nu$; hence $\Law(X_n)Q_T\wto\nu Q_T=\Law(Y^\nu|_{[0,T]})$. Combining this with \eqref{fwd:mixture-distance} and \eqref{fwd:unconditional-approximation} gives \eqref{fwd:convergent-initial-laws}.
\end{proof}

\subsection{Proof of Corollary~\ref{long:agreement}}

\begin{proof}
If \eqref{long:local-approx} failed for $\bar\gamma_n\equiv0$ and $\bar q_n\equiv1/\kappa$, there would exist a compact $K$, $T<\infty$, $\epsilon>0$, a subsequence, $x_n\in K$ and $u_n\in[0,T]$ with $\lim_{n\to\infty}x_n=x$, $\lim_{n\to\infty}u_n=u$ and $d_{\rm BL}(\Law(\widehat X^{n,x_n}(u_n)),\Law(Y_{u_n}^{x_n}))\ge\epsilon$, contradicting the weak convergence of both laws to $\Law(Y_u^x)$ (as in the proof of \eqref{dif:uniform-semigroup}). Since $\Law(Y_t^{n,x})=\Law(Y_t^x)$, \eqref{long:compact-attraction} implies \eqref{long:general-attraction}, so Theorem~\ref{long:general}(i) yields $\Law(X_n)\wto\pi$. For any probability measure $\nu$ and compact $K$,
\[
 d_{\mathrm{BL}}(\Law(Y_t^\nu),\pi)
 \le\sup_{x\in K}d_{\mathrm{BL}}(\Law(Y_t^x),\pi)+2\nu(K^c),
\]
so letting $t\to\infty$ via \eqref{long:compact-attraction} and exhausting $\mathbb R^d$ by compacts, we obtain $\Law(Y_t^\nu)\wto\pi$.

For $g\in C_b(\mathbb R^d)$ and $s\ge0$, $P_sg\in C_b(\mathbb R^d)$ by \eqref{dif:lipschitz-flow}, so for any fixed $x\in\mathbb R^d$,
\[
 \int P_sg\dd\pi=\lim_{t\to\infty}P_{t+s}g(x)=\int g\dd\pi.
\]
Hence $\pi$ is invariant, and unique since $\Law(Y_t^\nu)\wto\pi$ for every $\nu$. Finally, Corollary~\ref{fwd:theorem} with $\nu=\pi$ yields \eqref{long:stationary-window}.
\end{proof}

\subsection{Proof of Proposition~\ref{fwd:stability}}

\begin{proof}
\emph{Part (i).}
Throughout this part, $C$ denotes a generic constant independent of $n$, which may change from line to line. Define $\kappa_n:=\gamma_n/a_n$, $D_n:=2m-dv_1/(2\kappa_n)$ and $D:=2m-dv_1/(2\kappa)>0$, so that $\lim_{n\to\infty}\kappa_n=\kappa$ and $\lim_{n\to\infty}D_n=D$. Fix $\varepsilon\in(0,D)$. For large $n$, we have $a_n\le1$ and $\kappa/2\le\kappa_n\le2\kappa$; fix such $n$ and write $a:=a_n$, $\gamma:=\gamma_n$, $x:=X_n$ and $\Xi_n:=\frac{a}{2\sqrt\gamma}Z_n(\eta_n^--\eta_n^+)$, so that $\Delta_n=-aG_\gamma(x,Z_n)+\Xi_n$.

By Assumption~\ref{dif:assumptions}(4), $\mathbb E[\Xi_n\mid\mathcal H_n]=0$, so $\mathbb E[\Xi_n\mid\mathcal F_n]=0$ and $\mathbb E[\langle G_\gamma(x,Z_n),\Xi_n\rangle\mid\mathcal F_n]=0$. Using \eqref{fwd:dissipativity} and $|x+\sqrt\gamma Z|^2+|x-\sqrt\gamma Z|^2=2|x|^2+2\gamma|Z|^2$,
\[
 \mathbb E[|\Xi_n|^2\mid\mathcal F_n]
 =\frac{a^2}{4\gamma}\mathbb E_Z\!\left[|Z|^2\{v(x+\sqrt\gamma Z)+v(x-\sqrt\gamma Z)\}\right]
 \le\frac{ad}{2\kappa_n}(v_0+v_1|x|^2)+Ca^2.
\]
By \eqref{dif:bias}, \eqref{fwd:dissipativity} and Young's inequality,
\[
 -2a\langle x,\nabla U_\gamma(x)\rangle
 =-2a\langle x,\nabla U(x)\rangle-2a\langle x,\nabla U_\gamma(x)-\nabla U(x)\rangle
 \le-(2m-\varepsilon)a|x|^2+2Ma+Ca\gamma.
\]
Combining these bounds with \eqref{dif:mean} and \eqref{dif:estimator-moments} in $\mathbb E[|X_{n+1}|^2\mid\mathcal F_n]=|x|^2+2\langle x,\mathbb E[\Delta_n\mid\mathcal F_n]\rangle+\mathbb E[|\Delta_n|^2\mid\mathcal F_n]$ yields
\begin{equation}
 \mathbb E[|X_{n+1}|^2\mid\mathcal F_n]
 \le\bigl[1-(D_n-\varepsilon)a_n+Ca_n^2\bigr]|X_n|^2+Ca_n.
 \label{fwd:second-moment-recursion}
\end{equation}
For each fixed $n$, the same bounds with an $n$-dependent constant give $\mathbb E[|X_{n+1}|^2\mid\mathcal F_n]\le C_n(1+|X_n|^2)$, so $\mathbb E|X_n|^2<\infty$ for all $n$ by induction.

Set $\theta:=(D-\varepsilon)/2>0$ and $u_n:=\mathbb E|X_n|^2$. For all $n\ge N$ (with $N$ large enough that $|D_n-D|+Ca_n\le\theta$ and $\theta a_n\le1$), taking expectations in \eqref{fwd:second-moment-recursion}, we have
\[
 u_{n+1}\le(1-\theta a_n)u_n+Ca_n,
\]
whence $u_n\le\max\{u_N,C/\theta\}$ by induction. Thus $\sup_n\mathbb E|X_n|^2<\infty$, and tightness follows by Markov's inequality.

\emph{Part (ii).}
Recall $\Phi_2(x)=1+|x|^2$ from the proof of Lemma~\ref{dif:moments-containment}. By \eqref{fwd:dissipativity}, the generator $\mathcal A$ in \eqref{dif:generator} satisfies
\[
 \mathcal A\Phi_2(x)=-2\langle x,\nabla U(x)\rangle+\frac{d\,v(x)}{2\kappa}\le-D\Phi_2(x)+C
\]
for a constant $C\ge0$, so It\^o's formula and Gronwall's inequality give $P_1\Phi_2\le e^{-D}\Phi_2+C/D$.

For any compact $K\subset\mathbb R^d$, choose an open ball $O$ containing $K$ and the closed unit ball $B_0$. Since $v$ is continuous and positive, \eqref{dif:sde} is uniformly elliptic on $\overline O$, so its transition density killed upon exiting $O$ is continuous and positive on $(0,\infty)\times O\times O$. Hence there exists $c_K>0$ such that
\[
 P_1(x,A)\ge c_K\,\mathrm{Leb}(A\cap B_0)
 \qquad\text{for all }x\in K\text{ and Borel }A\subset\mathbb R^d.
\]
By Harris' theorem \citep[Theorem~1.2]{hairer2011harris}, $P_1$ has a unique invariant probability measure $\pi$ with $\int \Phi_2\dd\pi<\infty$, and $P_1^k(x,\cdot)$ converges geometrically in total variation to $\pi$ with constant proportional to $\Phi_2(x)$. For $s\ge0$, $\pi P_s$ is also $P_1$-invariant, so $\pi P_s=\pi$. Using $\sup_{0\le s\le1}P_s\Phi_2\le C\Phi_2$ and the fact that $d_{\mathrm{BL}}$ is bounded by the total variation distance, we obtain
\[
 d_{\mathrm{BL}}(P_t(x,\cdot),\pi)\le C\Phi_2(x)e^{-ct},\qquad x\in\mathbb R^d,\ t\ge0,
\]
for some $C,c>0$. In particular, \eqref{long:compact-attraction} holds, and part (i) with Corollary~\ref{long:agreement} completes the proof.
\end{proof}

\subsection{Proof of Corollary~\ref{long:two-error}}

\begin{proof}
By definition of $n'$, $t_{n'}\le t_n-T<t_{n'+1}$; since $a_{n'}\le1$, we have $s_n^{(n')}=t_n-t_{n'}\in[T,T+1]$ and $X_n=\widehat X(t_{n'}+s_n^{(n')})$. Applying Corollary~\ref{ti:forward} with $\xi_{n'}=X_{n'}$, $\bar\gamma_{n'}\equiv0$, $\bar q_{n'}\equiv1/\kappa$ and horizon $T+1$, together with $p\le3$ and $\sup_j\mathbb E|X_j|^2<\infty$ (Proposition~\ref{fwd:stability}(i)), yields
\[
 d_{\mathrm{BL}}\bigl(\Law(X_n),\Law(X_{n'})P_{s_n^{(n')}}\bigr)
 \le C R_{n'}(T+1)^{1/3}\,\mathbb E(1+|X_{n'}|^2)^{p/6}
 \le C R_{n'}(T+1)^{1/3}.
\]
By Proposition~\ref{fwd:stability}(ii) and $s_n^{(n')}\ge T$,
\[
 d_{\mathrm{BL}}\bigl(\Law(X_{n'})P_{s_n^{(n')}},\pi\bigr)
 \le\mathbb E\,d_{\mathrm{BL}}(P_{s_n^{(n')}}(X_{n'},\cdot),\pi)
 \le Ce^{-cT}\sup_j\mathbb E(1+|X_j|^2).
\]
The triangle inequality completes the proof.
\end{proof}

\subsection{Proof of Theorem~\ref{opt:pl}}

\begin{proof}
By Assumption~\ref{dif:assumptions}(1), $D^2U\preceq LI_d$ and $|\nabla U(x)|^2\le2LV(x)$ (evaluating the descent inequality at $x-\nabla U(x)/L$). By It\^o's formula, \eqref{eq:discrete-pl} and \eqref{eq:discrete-relative-variance}, the drift of $V(Y_t)$ satisfies
\[
 -|\nabla U(Y_t)|^2+\frac{v(Y_t)}{4\kappa}\Delta U(Y_t)
 \le\Bigl(-2\mu+\frac{Ldc}{4\kappa}\Bigr)V(Y_t)=-\rho V(Y_t).
\]
Applying It\^o's formula to $e^{\rho t}V(Y_t)$ up to the exit time from a ball and removing the stopping via Fatou's lemma and $V\ge0$ gives \eqref{opt:pl-bound}.

By \eqref{opt:pl-bound}, $|\nabla U|^2\le2LV$ and \eqref{eq:discrete-relative-variance}, we have $\mathbb E|\nabla U(Y_s)|^2\le2L\mathbb EV(Y_0)e^{-\rho s}$ and $\mathbb E[v(Y_s)]\le c\,\mathbb EV(Y_0)e^{-\rho s}$. Hence
\[
 \mathbb E\int_t^\infty|\nabla U(Y_s)|\dd s
 \le\frac{2\sqrt{2L\,\mathbb EV(Y_0)}}{\rho}e^{-\rho t/2},
 \qquad
 \mathbb E\int_t^\infty\frac{d\,v(Y_s)}{2\kappa}\dd s
 \le\frac{dc\,\mathbb EV(Y_0)}{2\kappa\rho}e^{-\rho t}.
\]
Thus the drift of \eqref{dif:sde} has finite total variation almost surely and the stochastic integral is an $L^2$-bounded martingale, so $Y_t\to Y_\infty$ almost surely for a finite limit $Y_\infty$. By Minkowski's integral inequality and It\^o's isometry,
\begin{align*}
 \bigl(\mathbb E|Y_t-Y_\infty|^2\bigr)^{1/2}
 &\le\int_t^\infty\bigl(\mathbb E|\nabla U(Y_s)|^2\bigr)^{1/2}\dd s
    +\left(\mathbb E\int_t^\infty\frac{d\,v(Y_s)}{2\kappa}\dd s\right)^{1/2}\\
 &\le\sqrt{\mathbb EV(Y_0)}
    \left(\frac{2\sqrt{2L}}{\rho}+\sqrt{\frac{dc}{2\kappa\rho}}\right)e^{-\rho t/2},
\end{align*}
which yields \eqref{opt:path-bound} and $L^2$ convergence. By continuity and Fatou's lemma, $\mathbb EV(Y_\infty)\le\liminf_{t\to\infty}\mathbb EV(Y_t)=0$, so $Y_\infty\in\argmin U$ almost surely.
\end{proof}

\subsection{Proof of Theorem~\ref{thm:discrete-pl}}

\begin{proof}
Throughout this proof, $C$ denotes a generic constant independent of $n$, and $C_\varepsilon$ a constant that may also depend on $\varepsilon$, both allowed to change from line to line. By Lemma~\ref{dif:characteristics} and \eqref{dif:bias},
\begin{equation}\label{eq:discrete-smoothing}
 \mathbb E_ZG_\gamma(x,Z)=\nabla U_\gamma(x),\qquad
 |\nabla U_\gamma(x)-\nabla U(x)|\le C\sqrt\gamma.
\end{equation}
From $G_\gamma(x,z)=\frac12zz^\top\int_{-1}^1\nabla U(x+r\sqrt\gamma z)\dd r$ and Assumption~\ref{dif:assumptions}(1), we have $|G_\gamma(x,z)|\le|\nabla U(x)||z|^2+\frac{L\sqrt\gamma}{2}|z|^3$, and hence
\begin{equation}\label{eq:discrete-direction-second}
 \mathbb E_Z|G_\gamma(x,Z)|^2\le C|\nabla U(x)|^2+C\gamma.
\end{equation}

Define $\kappa_n:=\gamma_n/a_n$, so that $\kappa/2\le\kappa_n\le2\kappa$ and $a_n\le1$ for $n\ge N_0$ (Section~\ref{fwd:subsection}). Fix $n\ge N_0$ and write $a:=a_n$, $\gamma:=\gamma_n=\kappa_na$, $x:=X_n$, $g:=\nabla U(x)$ and $\Xi_n:=\frac{a}{2\sqrt\gamma}Z_n(\eta_n^--\eta_n^+)$. By \eqref{dif:conditional-kernel}, $\mathbb E[\Xi_n\mid\mathcal H_n]=0$, the conditional cross term between $G_\gamma(x,Z_n)$ and $\Xi_n$ vanishes, and by symmetry of $Z$,
\begin{align}
 \mathbb E[\Delta_n\mid\mathcal F_n]&=-a\nabla U_\gamma(x),
 \label{eq:discrete-drift}\\
 \mathbb E[|\Xi_n|^2\mid\mathcal F_n]
 &=\frac{a}{4\kappa_n}\mathbb E_Z\!\left[|Z|^2\{v(x+\sqrt\gamma Z)+v(x-\sqrt\gamma Z)\}\right]
  =\frac{a}{2\kappa_n}\mathbb E_Z\bigl[|Z|^2v(x+\sqrt\gamma Z)\bigr].
 \label{eq:discrete-observation-second}
\end{align}
By quadratic growth of $v$ and induction from $\mathbb E|X_1|^2<\infty$, we have $X_n\in L^2$ and hence $\mathbb EV(X_n)<\infty$ for all $n$.

By Assumption~\ref{dif:assumptions}(1), $V(x+\sqrt\gamma Z)\le V(x)+\sqrt\gamma\langle g,Z\rangle+\frac{L\gamma}{2}|Z|^2$. Since $\mathbb E[|Z|^2Z]=0$, \eqref{eq:discrete-relative-variance} and \eqref{eq:discrete-observation-second} yield
\[
 \mathbb E[|\Xi_n|^2\mid\mathcal F_n]
 \le\frac{ac}{2\kappa_n}\mathbb E_Z\bigl[|Z|^2V(x+\sqrt\gamma Z)\bigr]
 \le\frac{adc}{2\kappa_n}V(x)+Ca^2,
\]
and combining with \eqref{eq:discrete-direction-second}, we obtain
\[
 \mathbb E[|\Delta_n|^2\mid\mathcal F_n]
 \le Ca^2|g|^2+\frac{adc}{2\kappa_n}V(x)+Ca^2.
\]
Using Assumption~\ref{dif:assumptions}(1), \eqref{eq:discrete-drift}, and the Young's inequality $a|g||\nabla U_\gamma(x)-g|\le\varepsilon a|g|^2+C_\varepsilon a^2$ (for $\varepsilon\in(0,1)$, by \eqref{eq:discrete-smoothing}), we obtain
\begin{align*}
 \mathbb E[V(X_{n+1})\mid\mathcal F_n]
 &\le V(x)-a\langle g,\nabla U_\gamma(x)\rangle+\frac L2\mathbb E[|\Delta_n|^2\mid\mathcal F_n]\\
 &\le V(x)-a(1-\varepsilon-Ca)|g|^2+\frac{Ldc}{4\kappa_n}aV(x)+C_\varepsilon a^2.
\end{align*}
Set $\rho_n:=2\mu-Ldc/(4\kappa_n)$, so $\lim_{n\to\infty}\rho_n=\rho$. Whenever $1-\varepsilon-Ca_n\ge0$, by \eqref{eq:discrete-pl}, we have
\[
 \mathbb E[V(X_{n+1})\mid\mathcal F_n]
 \le\bigl(1-(\rho_n-2\mu\varepsilon)a_n+Ca_n^2\bigr)V(X_n)+C_\varepsilon a_n^2.
\]
Fix $\theta\in(0,\rho)$ and pick $\varepsilon>0$ with $\rho-2\mu\varepsilon>\theta$. Since $\lim_{n\to\infty}\rho_n=\rho$ and $\lim_{n\to\infty}a_n=0$, there exists $N_\theta\ge N_0$ such that for all $n\ge N_\theta$,
\begin{equation}\label{eq:discrete-contraction}
 \mathbb E[V(X_{n+1})\mid\mathcal F_n]
 \le(1-\theta a_n)V(X_n)+C_\varepsilon a_n^2,
 \qquad 0\le1-\theta a_n\le1.
\end{equation}

Set $u_n:=\mathbb EV(X_n)$ and fix $r>0$. Enlarging $N_\theta$ so that $C_\varepsilon a_n\le r$ for $n\ge N_\theta$ and setting $B:=r/\theta$, \eqref{eq:discrete-contraction} gives $u_{n+1}-B\le(1-\theta a_n)(u_n-B)$, whence
\[
 (u_n-B)_+\le(u_{N_\theta}-B)_+\exp\Bigl(-\theta\sum_{k=N_\theta}^{n-1}a_k\Bigr).
\]
Since $\sum_ka_k=\infty$, letting $n\to\infty$ and then $r\downarrow0$, we have $\lim_{n\to\infty}u_n=0$. Iterating \eqref{eq:discrete-contraction} from $N_\theta$ and using $1-\theta a_k\le e^{-\theta a_k}$ yields \eqref{eq:discrete-general-rate} with $C_\theta:=C_\varepsilon$.

If $\sum_na_n^2<\infty$, then by \eqref{eq:discrete-contraction}, $V(X_n)+C_\varepsilon\sum_{k\ge n}a_k^2$ ($n\ge N_\theta$) is a nonnegative supermartingale and
\[
 \theta\sum_{n=N_\theta}^\infty a_n\mathbb EV(X_n)
 \le\mathbb EV(X_{N_\theta})+C_\varepsilon\sum_{k\ge N_\theta}a_k^2<\infty.
\]
Hence $V(X_n)$ converges almost surely and $\sum_na_nV(X_n)<\infty$ almost surely; since $\sum_na_n=\infty$, $V(X_n)\to0$ almost surely.

Suppose $a_n=A/n$ for all large $n$, and fix $\beta\in(0,\min\{A\rho,1\})$. Choose $\theta\in(0,\rho)$ with $\beta<A\theta$. For all large $n$, \eqref{eq:discrete-contraction} reads
\[
 u_{n+1}\le\left(1-\frac{A\theta}{n}\right)u_n+\frac{C_\varepsilon A^2}{n^2}.
\]
By convexity of $t\mapsto(1+t)^{-\beta}$, $(1+1/n)^{-\beta}\ge1-\beta/n$, so for any $K_\beta>0$,
\[
 K_\beta(n+1)^{-\beta}-\left(1-\frac{A\theta}{n}\right)K_\beta n^{-\beta}
 \ge K_\beta(A\theta-\beta)n^{-\beta-1}.
\]
Since $\beta<1$, we can pick $N$ and $K_\beta$ such that $u_N\le K_\beta N^{-\beta}$ and $K_\beta(A\theta-\beta)n^{-\beta-1}\ge C_\varepsilon A^2n^{-2}$ for $n\ge N$. Induction then yields $u_n\le K_\beta n^{-\beta}$ for $n\ge N$, proving \eqref{eq:discrete-harmonic-rate}.
\end{proof}

\subsection{Proof of Corollary~\ref{long:unique-optimizer}}

\begin{proof}
By \citep[Theorem~2 and Appendix~A]{karimi2020linear}, \eqref{eq:discrete-pl}, uniqueness of $x_*$ and Assumption~\ref{dif:assumptions}(1) give
\[
 \frac\mu2|x-x_*|^2\le V(x)\le\frac L2|x-x_*|^2.
\]
Combining this with Theorem~\ref{thm:discrete-pl} yields $X_n\to x_*$ in $L^2$, \eqref{long:unique-general-rate}, and almost-sure convergence when $\sum_na_n^2<\infty$. Similarly, Theorem~\ref{opt:pl} with $\argmin U=\{x_*\}$ and \eqref{opt:pl-bound} give the assertions for $Y_t$.
\end{proof}

\bibliographystyle{plainnat}
\bibliography{ref}

\end{document}